\documentclass[11pt,a4paper]{article}
\usepackage[T1]{fontenc}
\usepackage{lmodern,amsmath,amssymb,amsthm,mathtools,microtype}
\usepackage[hmargin=26mm,vmargin=24.5mm]{geometry}
\usepackage{array,xcolor}
\usepackage{tikz}
\usetikzlibrary{decorations.pathmorphing,decorations.pathreplacing}
\usepackage[colorlinks=true,linkcolor=blue!38!black,citecolor=blue!38!black,urlcolor=blue!38!black]{hyperref}
\hypersetup{pdfauthor={Tianyi Bai, Chenlin Gu, Yuval Peres},pdftitle={The minimal spanning forest is disconnected in high dimensions}}
\newtheorem{theorem}{Theorem}[section]
\newtheorem{proposition}[theorem]{Proposition}
\newtheorem{lemma}[theorem]{Lemma}
\newtheorem{definition}[theorem]{Definition}
\newtheorem{corollary}[theorem]{Corollary}
\newtheorem{remark}[theorem]{Remark}
\numberwithin{equation}{section}
\newcommand{\capacity}{\mathop{\mathtt{Cap}}\nolimits}
\newcommand{\E}{\mathbb E}
\newcommand{\PP}{\mathbb P}
\newcommand{\Z}{\mathbb Z}
\newcommand{\one}{\mathbf 1}

\newcommand{\step}[1]{\par\smallskip\noindent\textit{#1.}\enspace}
\newcommand{\clu}{\mathfrak{C}}
\newcommand{\MF}{\hyperref[eq:MF]{\textup{(MF)}}}
\title{The minimal spanning forest is disconnected in high dimensions}
\author{Tianyi Bai\textsuperscript{1}, Chenlin Gu\textsuperscript{2}, Yuval Peres\textsuperscript{3} \\[5pt]
\begin{minipage}{0.92\textwidth}\centering\footnotesize
\textsuperscript{1}State Key Laboratory of Mathematical Sciences, Academy of Mathematics and Systems Science, Chinese Academy of Sciences, Beijing, China.\quad
\href{mailto:tianyi.bai73@amss.ac.cn}{\nolinkurl{tianyi.bai73@amss.ac.cn}}
\\[3pt]
\textsuperscript{2}Yau Mathematical Sciences Center, Tsinghua University, Beijing, China.\quad
\href{mailto:gclmath@tsinghua.edu.cn}{\nolinkurl{gclmath@tsinghua.edu.cn}}\\[3pt]
\textsuperscript{3}Beijing Institute of Mathematical Sciences and Applications, Beijing, China.\quad
\href{mailto:yperes@gmail.com}{\nolinkurl{yperes@gmail.com}}
\end{minipage}}

\DeclarePairedDelimiterX\intff[2]{[}{]}{#1,#2}
\DeclarePairedDelimiterX\intfo[2]{[}{)}{#1,#2}
\DeclarePairedDelimiterX\intof[2]{(}{]}{#1,#2}
\DeclarePairedDelimiterX\intoo[2]{(}{)}{#1,#2}

\DeclarePairedDelimiter{\braces}{\lbrace}{\rbrace}
\DeclarePairedDelimiterX{\setof}[2]{\lbrace}{\rbrace}{#1\,{:}\,#2}
\DeclarePairedDelimiterX{\bracksof}[2]{[}{]}{#1\,\delimsize\vert\,#2}
\DeclarePairedDelimiterX{\parsof}[2]{(}{)}{#1\,\delimsize\vert\,#2}

\date{}
\begin{document}
\maketitle

\begin{abstract}
We prove that the minimal spanning forest has infinitely many components
almost surely on the nearest-neighbor and spread-out lattices $\mathbb Z^d$ for $d\ge 7$. We also show that the probability that two vertices at distance $r$ belong to the same
tree is of order $r^{6-d}$, and the probability that invasion percolation
from one vertex visits the other is of order $r^{4-d}$.
More generally, for the finite-range models considered here in $d>6$,
these conclusions follow whenever the critical Bernoulli percolation
two-point function is of order $r^{2-d}$.
To prove the upper bound on forest connectivity, we condition on the first invasion and estimate where the
second invasion first meets it. For the lower bound, we study the
probability that both invasions enter a common critical cluster. As a corollary, we show that within distance $r$ of the
origin, the invasion has expected volume of order $r^4$,
and the tree containing the origin has expected volume of order $r^6$.
\end{abstract}

\section{Introduction}

Consider $\mathbb Z^d$ and its spread-out variant.
For integers $d,R\ge1$, let $G_d(R)$ be the graph with vertex set $\mathbb Z^d$ and edge set
\[
\{(x,y)\,:\,0<\|x-y\|_1\le R\}.
\]
In particular, $G_d(1)$ is the
usual nearest-neighbor lattice.

On $G_d(R)$, we consider the minimal spanning forest $F$:
assign i.i.d. labels uniformly distributed in $[0,1]$ to the edges. The free minimal spanning forest consists of the edges that are not the largest-labelled edge of any finite cycle; we denote it by $F$. Since $G_d(R)$ is transitive and amenable, $F$ agrees almost surely with the wired
minimal spanning forest of \cite[Proposition~3.5(c)]{LPS}.

Equivalently, $F$ can be described by invasion percolation. Starting at any point $x$, the invasion $I(x)$ is the set of vertices given by Prim's algorithm as follows.
At each step, the edges from the visited set to unvisited vertices are
called \emph{frontier} edges. The labels on these edges are compared, where the one with least label is the
\emph{winning} edge, and its unvisited endpoint is added to $I(x)$.
Define
\[
g(x):=\PP(x\in I(0)), \qquad \tau_F(x):=\PP(I(0)\cap I(x)\ne\varnothing).
\]
By \cite[Proposition~2.1 and Theorem~4.2]{Alex95}, the invasion and minimal spanning forest are connected via
\[
F = \bigcup_{x \in \mathbb Z^d} I(x),\qquad
 \tau_F(x)=\PP(0\text{ and }x\text{ belong to the same tree of }F).
\]
In this paper, we study the connectivity of $F$ in high dimensions through estimates of $g$ and $\tau_F$.
\begin{theorem}\label{thm:main}
For every $d\ge 7$, on the
      nearest-neighbor lattice $G_d(1)=\mathbb Z^d$, $F$ has infinitely many
      components almost surely.
In both cases, uniformly in $x\in\mathbb Z^d$,
\begin{equation}\label{eq:main}
  g(x)\asymp (1+|x|)^{4-d},\qquad
  \tau_F(x)\asymp (1+|x|)^{6-d}.
\end{equation}
\end{theorem}

Invasion percolation is closely related to the critical Bernoulli percolation.
On the Bernoulli percolation with parameter $p$, denote the two-point function by
\[\tau_p(x):=\PP_p(0\leftrightarrow x).\]
At criticality $p_c=p_c(G_d(R))$, we consider the condition
\phantomsection
\begin{equation*}\label{eq:MF}\tag*{(MF)}
 c(1+|x|)^{2-d}\le \tau_{p_c}(x)\le C(1+|x|)^{2-d}.
\end{equation*}

\begin{theorem}\label{thm:criterion}
Fix $d\ge 7$ and any finite integer range $R\ge1$. Suppose that (MF) holds for
some $0<c\le C<\infty$ and all $x\in\mathbb Z^d$,
then \eqref{eq:main} holds on $G_d(R)$ (with comparison constants
depending on $d$, $R$ and on the constants $c,C$ in \MF) and its minimal spanning
forest $F$ has infinitely many components almost surely.
\end{theorem}

\begin{remark}\leavevmode
\begin{itemize}
\item When $d=7,8$, the forest $F$ is disconnected, while $\sum_x g(x)^2$ diverges. These cases lie beyond
the square-summability criterion of Newman and Stein \cite[Sections~4--5]{NS}.
\item Under the hypotheses of Theorem~\ref{thm:criterion}, let $T(0)$ be the component of the origin in $F$; then we immediately obtain the following volume estimates. For $r\ge1$,
\[
 \E\big[\big|I(0)\cap[-r,r]^d\big|\big]\asymp r^4,\qquad
 \E\big[\big|T(0)\cap[-r,r]^d\big|\big]\asymp r^6.
\]

\end{itemize}
\end{remark}

\subsection{History and related work}

Chayes, Chayes and Newman
\cite[Appendix, Theorem~A.1]{CCN85} proved that, on $\mathbb Z^2$,  invasion clusters from
different seeds have finite symmetric difference almost surely. Alexander
\cite[Proposition~2.1 and Theorem~4.2]{Alex95} identified the forest bonds
through invasion on the lattice and characterized membership in the same
forest tree by finite symmetric difference. Aizenman, Burchard, Newman
and Wilson \cite[Sections~1.a and~6.b]{ABNW} used invasion to construct
finite-volume minimal spanning trees in the planar model. Alexander
and Molchanov \cite{AM94} proved that the nearest-neighbor square
lattice has a single one-ended forest tree. Alexander gave a proof of
connectivity by planar duality \cite[Theorems~2.5--2.6 and Example~2.7]{Alex95}.
Newman, Tassion and Wu \cite{NTW} proved connectivity on slabs of fixed
thickness. For planar invasion, Bock and Damron \cite{BD} studied the
probability of accepting edges with labels near $p_c$. J\'arai's planar
proof uses a related stopping time: once invasion takes an edge of the
infinite cluster at a chosen supercritical level, all subsequent
vertices belong to that cluster \cite[Section~3, before (3.7)]{Jarai03}.

Newman and Stein \cite{NS94,NS} related the number of trees in the
minimal spanning forest to the number of ground states of a highly
disordered spin glass. They constructed the forest as the union of
invasions from all seeds and proved that square summability of $g$
implies the existence of infinitely many disjoint invasion clusters
\cite[Sections~4--5]{NS}. A comparison with two independent sets of fractal dimension four, whose
intersection is empty once the ambient dimension exceeds eight, led them to suggest $8$
as the critical dimension.
Van der Hofstad and J\'arai \cite{HJ} gave a heuristic for
$g(x)\sim c\|x\|_2^{4-d}$ in their study of the high-dimensional
incipient infinite cluster. Jackson and Read \cite[Section~II.E]{JR}
examined the edge by which one invasion first meets another. They predicted the critical dimension $6$, together with volume exponent
$6$ above it, in agreement with their wired Bethe-lattice calculation. Lyons,
Peres and Schramm \cite[Propositions~3.3--3.4 and Question~6.8]{LPS}
gave the general wired-forest formulation and recorded the lattice
connectivity question of Newman and Stein.

For invasion percolation on a regular tree, Angel, Goodman, den Hollander
and Slade \cite{AGdHS} obtained scaling limits for the multipoint functions
and for the volume of the invasion cluster.

The triangle condition in high-dimensional percolation was verified by Hara and Slade \cite{HS} for the nearest-neighbor model in $d \geq 19$ and the spread-out model $d>6$. In these cases Hara, van der Hofstad and Slade established the two-point function estimate \MF{} in \cite{HHS}. Later, Fitzner and van der Hofstad \cite{FH} reduced the dimension to $d\ge11$ for the nearest-neighbor percolation. Recently, Duminil-Copin and Panis
\cite[Theorems~1.1 and~1.3]{DCP} gave a new proof of the critical estimate \MF{} for every $d>6$, and
obtained subcritical and half-space bounds.

\subsection{Outline of the proof}

Throughout, assume \MF{} with $d>6$.
In Section~\ref{sec:percolation}, we collect preliminary percolation estimates. Section~\ref{sec:reduction} reduces the upper bounds of \eqref{eq:main}
to local estimates
\eqref{eq:occ} and \eqref{eq:exit}.
They will be proved in Section~\ref{sec:sharp-exit} based on estimates in
previous sections.
Section~\ref{sec:sharp-lower} will give the matching lower bounds, and then we conclude with the main theorems in Section~\ref{sec:proofs}.

The main arguments are developed in Sections~\ref{sec:local-exploration}--\ref{sec:sharp-radius}. Section~\ref{sec:local-exploration} studies percolation at a slightly supercritical level $p_c+b$. Section~\ref{sec:capacity} uses capacity estimates on before-contact events.
Section~\ref{sec:mass} gives moment estimates of the volume and energy
before contact. Section~\ref{sec:sharp-radius} controls the number and
diameters of the cluster tests (defined in Section \ref{sec:local-exploration}), and obtains tail estimates of the before-contact set.

\subsection{Notation}\label{sec:notation}

Below we fix the interaction range $R$ (as in $G_d(R)$). All cubes use the $\ell^\infty$
norm, in the sense that $|x|:=\|x\|_\infty$.
We use $C$ to denote positive numerical constants that may differ from line to line, and may depend on $d$ and $R$.
We denote $k_j(x):=(1+|x|)^{j-d}$, which satisfies the standard convolution bound
\begin{equation}\label{eq:kernel}
 k_i*k_j\le Ck_{i+j}\qquad(i,j>0,\ i+j<d).
\end{equation}
For a finite set $U\subset\Z^d$ and $j>0$ we write
\begin{equation}\label{eq:energy}
 \mathcal E_j(U):=\sum_{u,v\in U}k_j(u-v)
\end{equation}
for the corresponding Dirichlet energy; only $j=2$ and $j=4$ occur below.

A \emph{labelled graph} is a subgraph of $G_d(R)$ whose edges carry the labels
$L_e$. For a vertex set $A$, write $H[A]$ for the subgraph induced on $A$; for a set
$F$ of edges, $H-F$ is $H$ with the edges in $F$ deleted. For a set $A$ of vertices, a level $p\in(0,1]$ and a
labelled graph $H$, define
\[
 \clu_A(p;H):=\big\{y\in V(H):\ \exists\,a\in A\text{ and a path }a\to y
 \text{ inside }H\text{ with all labels}<p\big\},
\]
and $\clu_z(p;H):=\clu_{\{z\}}(p;H)$, with the convention that $\clu_z(p;H):=\varnothing$ if
$z\notin V(H)$. Inside the notation $\clu_z(\cdot,H)$, we write $p_c$ for $p_c(H)$ by default.

\section{Fundamental percolation estimates}\label{sec:percolation}

In this section, we collect fundamental estimates on Bernoulli percolation used in the rest of the
paper.
Let $B(z,r):=\{y:|z-y|\le r\}$,
$\partial_R B$ be the vertices of $B$ with a neighbor outside $B$, which means the outermost $R$ layers since our model is $G_d(R)$.
Denote
\[\tau_p^A(x,y):=\PP_p(x\leftrightarrow y\text{ in }A).\]

\begin{lemma}\label{lem:percolation-inputs}
Assume \MF{} and $d>6$. The following three estimates hold.
\begin{enumerate}
\item For $0\le \delta \le p_c/2$ and $r\ge 2R+2$,
\begin{equation}\label{eq:arm}
 \PP_{p_c-\delta}(z\leftrightarrow\partial_R B(z,r))
 \le C r^{-2}\exp(-c r\sqrt \delta).
\end{equation}
Moreover, at $\delta=0$, all clusters are finite almost surely.
\item Let $\mathbb H$ be the half-space of $\mathbb Z^d$. If $z,y\in\mathbb H$
and $z$ is within distance $R$ of its face ($\partial\mathbb H$), then
$\tau_{p_c}^{\mathbb H}(z,y)\le C_R k_1(y-z)$.
\item For every finite $A$ and $z\in A$, uniformly in $A,z$,
\begin{equation}\label{eq:pioneer}
 p_c\sum_{\substack{v\in A,\ w\notin A\\v\sim w}}\tau_{p_c}^A(z,v)\le C.
\end{equation}
\end{enumerate}
\end{lemma}

\begin{proof}
The one-arm bound \eqref{eq:arm} follows from
Hutchcroft, Michta and Slade \cite[Section~1.2 and Theorem~1.2]{HMS}, on the graph with $\ell^1$ interaction range $R\ge1$.
Their bound holds for $p_c/2\le p\le p_c$. Summing it over the radii
$r-R+1,\ldots,r$ of the inner layers yields \eqref{eq:arm}.
At $p=p_c$ all clusters are finite almost surely. Indeed, by \MF{} and FKG, (see also \cite{KN}) \[\PP_{p_c}(0\leftrightarrow\infty)^2\le\PP_{p_c}(0\leftrightarrow x)\le
C(1+|x|)^{2-d}\to0\]
as $|x|\to\infty$.

Both papers of Panis and Schapira \cite[Section~1]{PS,PSflux} define
the spread-out graph by $0<\|u-v\|_1\le R$, with $R\ge1$, and use
\MF{} as their condition $(*)$. For the half-space estimate, take the boundary
plane to be $x_1=0$ and put $s:=|y-z|$. The upper bound of
\cite[Theorem~1.4, (1.8)]{PS} gives
\[
 \tau_{p_c}^{\mathbb H}(z,y)
 \le C\frac{(1+\min\{z_1,s\})(1+\min\{y_1,s\})}{1+s^d}
 \le C_R k_1(y-z)
\]
when $z_1\le R$.

Equation~\eqref{eq:pioneer} is given by \cite[(1.5) and Theorem 1.4]{PSflux}.
\end{proof}

\begin{lemma}\label{lem:local}
There is a constant $c_{\rm cube}>0$ such that, if $B$ is a cube of radius $\ell\ge1$ and $A\subset B$, and
\[
p_c\le p\le p_c+c_{\rm cube}\ell^{-2},
\]
then
\[
\tau^A_p(y,z)\le Ck_2(y-z).
\]
Moreover, if $z$ belongs to the inner $R$ layers of a face (of $B$), then there is $C_R$ depending on $R$ such that
\[
\tau^A_p(y,z)\le C_R k_1(y-z).\]
\end{lemma}
\begin{proof}

Superpose independent sprinkling of density $\frac{p-p_c}{1-p_c}$ on the critical
configuration. Splitting a simple open path at its first noncritical
edge and applying the van den Berg--Kesten inequality (BK) \cite{BK} in the product of the 2 layers gives
\begin{equation}\label{eq:sprinkle-bk}
 \tau_p^B(z,y)\le\tau_{p_c}^B(z,y)+C (p-p_c)
  \sum_{u,v\in B:\ u\sim v}\tau_{p_c}^B(z,u)\tau_p^B(v,y).
\end{equation}
Shift by an edge changes $k_j$ by at most a constant factor. Put
\[
 A_B:=\max_{y,z\in B}\frac{\tau_p^B(z,y)}{k_2(y-z)},
\]
which is finite because $B$ is finite. Insert
$\tau_{p_c}^B\le\tau_{p_c}\le Ck_2$ (by \MF) and
$\tau_p^B(v,y)\le A_Bk_2(y-v)$ into \eqref{eq:sprinkle-bk}. Using
$k_2*k_2\le Ck_4$ from \eqref{eq:kernel} and $k_4(y-z)\le(1+2\ell)^2k_2(y-z)$ for $y,z\in B$,
we have
\[
 \tau_p^B(z,y)\le Ck_2(y-z)+C(p-p_c)A_B\,k_4(y-z)
 \le \big[C+C(p-p_c)(1+\ell)^2A_B\big]k_2(y-z),
\]
so $A_B\le C+C(p-p_c)(1+\ell)^2A_B$. Choose $c_{\rm cube}$ small enough such that
$C(p-p_c)(1+\ell)^2\le1/2$, and absorb to obtain $A_B\le 2C$. From a boundary layer, the first critical kernel is at most
$C_R k_1$ by the containing half-space. Since $k_1*k_2\le Ck_3$ by \eqref{eq:kernel},
the error is at most $C(p-p_c) k_3(y-z)\le C'k_1(y-z)$. Restriction to
a smaller domain decreases all connection probabilities.
\end{proof}

\section{Weak-exit reduction}
\label{sec:reduction}

Return to the study of upper bounds in \eqref{eq:main}. We shall watch how two invasion clusters
$I(0)\ne I(x)$ interact.
Since our graph $G_d(R)$ is transitive, everything about clusters starting with seed $0$ works for general cases after translation. Thus, whenever we study a single cluster, we may assume without loss of
generality that its seed is the origin.

Let $e=(w,u)$ be an edge connecting $I(0)$ to
$I(x)$, then $w\in I(0)$ and $u\notin I(0)$. After $w$ is added to $I(0)$, when $I(0)$ continues to grow, the edge $e$ is compared at every step.

To further describe this, we introduce the \emph{weak-exit model} as follows.
\begin{definition}\label{def:weak-exit}
Arbitrarily fix a finite set $D\subset\Z^d$ containing the origin.
Assign labels $(L_e)$ to edges with at least 1 endpoint in $D$ in an i.i.d. manner by
\[
 L_e\sim
 \begin{cases}
  \operatorname{Unif}[0,1], & \text{if both endpoints of $e$ lie in $D$},\\
  \operatorname{Unif}[p_c,1], & \text{if exactly 1 endpoint lies in $D$}.
 \end{cases}
\]
Then run the invasion from the origin until it exits $D$. We name this dynamic $\mathbb P^D$. We call edges within $D$ \emph{interior} edges, edges from $D$ to $D^c$ \emph{weak exits}, and we denote (in particular, under $\mathbb P^D$ we only consider the invasion from the origin, so it makes sense to say ``the invasion'')
\[
g_D(y):=\mathbb P^D(\text{the invasion visits }y), \,y\in D.
\]

Moreover,
we may contract $D^c$ to a single vertex $\infty$, and write
$D\cup\{\infty\}$ for the resulting labelled graph. This allows us to use
$\clu_z(p;D\cup\{\infty\})$ for clusters in the bond percolation sense under $\mathbb P^D$.
\end{definition}

Our main objective is to give the upper bound in \eqref{eq:main}, which will be achieved in Section~\ref{sec:sharp-exit}.
\begin{proposition}[Interior visits and the first exit]\label{prop:point}
Assume \MF{} in $d>6$.
Uniformly over finite sets $D$ containing the origin, for all $y\in D$ and $w\in D^c$,
\begin{align}
 g_D(y)&\le C k_4(y),\label{eq:occ}\\
 \PP^D(\text{first exit from }D\text{ is at }w)&\le C k_2(w).\label{eq:exit}
\end{align}
\end{proposition}

We begin by
an immediate lemma, which extends Definition \ref{def:weak-exit} in a conditional sense.
\begin{lemma}\label{lem:cond-product}
Let $(L_e)$ be independent with $L_e\sim\mathtt{Unif}[a_e,1]$, where $a_e\in\{0,p_c\}$. For every set $A$, denote $\partial A$ the set of edges that connects $A$ and $A^c$.
Let $\mathcal E_A$ be an event determined by the edges in $A$. Fix $f(e)\in[a_e,1)$ for $e\in\partial A$ and put
\[
 \mathcal E:=\mathcal E_A\cap\{L_e>f(e)\ \text{ for every }e\in\partial A\}.
\]
Then, conditionally on $\mathcal E$, the labels $(L_e)$ are independent, with
\begin{enumerate}
\item $L_e\sim\mathtt{Unif}[f(e),1]$ for every $e\in\partial A$,
\item $L_e\sim\mathtt{Unif}[a_e,1]$ for every edge with both endpoints outside $A$,
\item inside $A$ the law is $\PP(\cdot\mid\mathcal E_A)$.
\end{enumerate}
\end{lemma}

\begin{corollary}\label{cor:unused-labels}
Suppose that the critical clusters are finite almost surely. Let $T:=I(0)$ and order the
winning edges and their labels. Given $T$ and that record, the labels are independent, and for
every edge $e=(u,v)$ with at least one endpoint outside $T$,
\begin{itemize}
\item if $u,v\notin T$, then $L_e\sim\mathtt{Unif}[a_e,1]$, that is, $\mathtt{Unif}[0,1]$ for an
interior edge and $\mathtt{Unif}[p_c,1]$ for a weak exit;
\item if $u\in T$, then $L_e\sim\mathtt{Unif}[s_e,1]$, where $s_e\ge p_c$ is the supremum of all
winning labels selected while $e$ was a frontier edge.
\end{itemize}
\end{corollary}

\begin{proof}
Apply Lemma~\ref{lem:cond-product} by taking $A:=T$, $f(e):=s_e$, and letting $\mathcal E_A$ be the event that the labels inside $T$ agree with the record.
\end{proof}

Before proceeding, we prove \eqref{eq:main} assuming Proposition~\ref{prop:point}.
\begin{proposition}\label{prop:upper}
Assume \MF{} in $d>6$. Then, uniformly in $x\in\mathbb Z^d$,
\[
  g(x)\le Ck_4(x),\qquad \tau_F(x)\le Ck_6(x).
\]
\end{proposition}

\begin{proof}

Fix $x$. The cluster $I(x)$ is a translate of $I(0)$, so $\PP(y\in I(x))=g(y-x)$.

Write $D_M:=B(0,M)$ with $M\ge|y|$, and denote
\[
g^{(M)}(y-x):=\PP(y\text{ is visited before
the first exit from }D_M).
\]
In particular, as $M\rightarrow\infty$,
$g^{(M)}(y-x)\to g(y-x)$.

Replacing the label of every
edge from $D_M$ to $D_M^c$ by $p_c+(1-p_c)L_e$ preserves the interior labels, gives the
law of Definition~\ref{def:weak-exit}, and only delays the exit. Therefore,
\[g(y-x)\le\liminf_{M}g_{D_M}(y-x).\]
Combining this with \eqref{eq:occ} for $D=D_M$ and letting $M\to\infty$ gives
\begin{equation}\label{eq:full-g}
 g(y-x)=\PP(y\in I(x))\le C k_4(y-x).
\end{equation}
We remark that \eqref{eq:occ} is restricted to the limit in $M$, and does not work on a fixed $D$.

For any deterministic $T$ not containing $x$, the weak-exit law for the invasion
from $x$ with target $T$ is the translate by $x$ of the law $\PP^{\,T^c-x}$ of
Definition~\ref{def:weak-exit}. Let
$D:=B(0,M)\setminus(T-x)$ with $M>(n+1)R$. Then up to step $n$, the invasion cannot
reach the outer boundary of $D$, so its first hit of $T-x$ by step $n$ agrees with
that under $\PP^{\,T^c-x}$. Applying \eqref{eq:exit} and letting $n\to\infty$, the
probability that the first hit of $T$ is at $w\in T$ is at most $Ck_2(w-x)$.

Write $T:=I(0)$ and condition on the ordered history $\mathcal H_0$ of the invasion from $0$ together with its winning labels.
By Lemma \ref{lem:percolation-inputs}(1), the critical clusters are finite almost surely.
By Corollary~\ref{cor:unused-labels}, for $x\notin T$ the boundary labels are $\mathtt{Unif}[s_e,1]$ with $s_e\ge p_c$. By stochastic domination,
\[\PP(I(x)\cap T\ne\varnothing)\le\mathbb P^{\,T^c-x}(I(0)\cap(T-x)\ne\varnothing).\]
Summing
\eqref{eq:exit} over possible locations of the first hit, we have
\[
 \PP\big(I(x)\cap T\ne\varnothing\mid\mathcal H_0\big)
 \le \one_{\{x\in T\}}+
 C\sum_{w\in T} k_2(x-w).
\]

By \cite[Proposition~2.1 and Theorem~4.2(i),(iii)]{Alex95} and
\cite[Propositions~3.3 and~3.4]{LPS}, two seeds lie in the same tree of $F$
exactly when $I(0)\cap I(x)\ne\varnothing$, because every invasion edge is a
forest edge, and $|I(0)\triangle I(x)|<\infty$ whenever the seeds are
joined, and we know the clusters are infinite. The free and wired forests agree here by
transitivity and amenability \cite[Proposition~3.5(c)]{LPS}, so
\[
 \tau_F(x)=\PP\big(I(0)\cap I(x)\ne\varnothing\big)
 =\E[\PP\big(I(x)\cap T\ne\varnothing\mid\mathcal H_0\big)].
\]
Using $g(w)=\PP(w\in T)$, we conclude from \eqref{eq:full-g} and \eqref{eq:kernel} that
\begin{equation}\label{eq:full-tau}
 \tau_F(x)\le g(x)+C\sum_{w}g(w)k_2(x-w)
 \le C(k_4*k_2)(x)\le C'k_6(x).
\end{equation}

Finally, fix $m$ and take $m$ deterministic seeds at pairwise distance at
least $K$. By \eqref{eq:full-tau} and translation invariance, the probability that two of
them belong to the same tree of $F$ is at most $C(1+K)^{6-d}$, so the probability that
some two of them share a tree is at most $\binom m2C(1+K)^{6-d}$. For large enough $K$, this probability $<1/2$. The
event that $F$ has at most $m$ components is invariant under translations, hence has
probability $0$ by triviality of the translation-invariant $\sigma$-field. Therefore, $F$ has at
least $m$ components almost surely. The conclusion follows since $m$ is arbitrary.
\end{proof}

\section{First contact}\label{sec:local-exploration}
Proposition~\ref{prop:point} asserts two different orders of magnitude, for
an interior visit and for a first exit at a prescribed site. The difference
between them comes from the edge used for the exit. In the weak-exit
model of Section~\ref{sec:reduction}, an exit edge with label above
$p_c+b$ can be taken only from a vertex visited before the invasion
finds a path to $D^c$ at that level.

\begin{definition}\label{def:first-contact}
Fix a finite set $D$ containing the origin. For $0\le b<1-p_c$, let
\[
S_b(D):=D^c\cup\setof{x\in D}{\text{ there is a path }x\rightarrow D^c\text{ with all labels}\le p_c+b},
\]
write $S_b^{\circ}(D):=S_b(D)\cap D$.
With the notation of Section~\ref{sec:notation},
$S_b^{\circ}(D)=\clu_{\infty}(p_c+b;D\cup\{\infty\})$. The first visit along an invasion path to $S_b(D)$ is called the
\emph{first contact}. The primary goal of this section is to evaluate first contacts.

Write
\[
 V_b(D):=\setof{x\not\in S_b(D)}{x\text{ is visited strictly before the first visit to }S_b(D)},
\]
and $X_b(D):=|V_b(D)|$; thus $V_b(D)$ is the set of vertices visited before the
first contact, and the vertex at which the contact occurs is not included. In particular,
if $0\in S_b(D)$ then $X_b(D)=0$.
\end{definition}

Contact occurs either in $D^c$, where it coincides with the exit and the
contact vertex is a weak exit, or inside $D$, at a vertex of $S_b^{\circ}(D)$; when
$0\in S_b^{\circ}(D)$ it occurs at time zero. When contact occurs at a vertex of $S_b^{\circ}(D)$, the entering edge comes from $D\setminus S_b(D)$ and, by definition of $S_b^{\circ}(D)$, has label $>p_c+b$. This edge is chosen by the invasion, so every competing frontier at that instant has label greater than $p_c+b$.

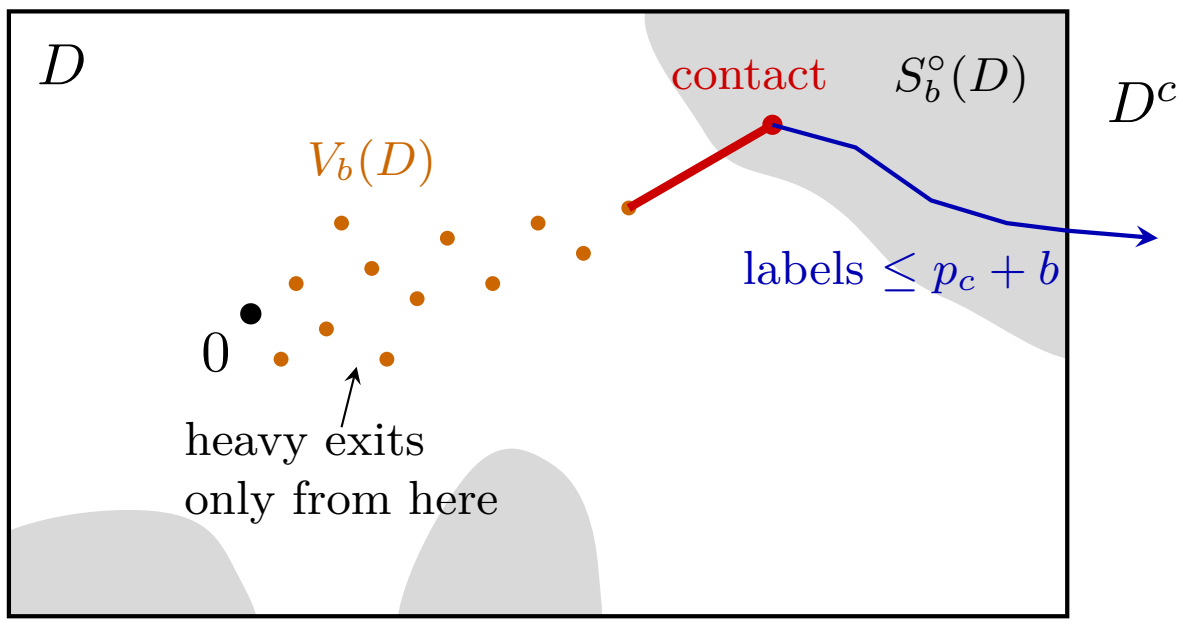
\begin{figure}[ht]
\centering
\begin{tikzpicture}[scale=1,>=stealth]
  \begin{scope}
    \clip (0,0) rectangle (7,4);
    \fill[gray!30] plot[smooth cycle,tension=0.8] coordinates {(4.5,4.3) (4.6,3.2) (5.4,2.75) (6.2,2.1) (7.4,1.9) (7.4,4.3)};
    \fill[gray!30] plot[smooth cycle,tension=0.8] coordinates {(-0.3,0.4) (0.9,0.7) (1.5,0.3) (1.4,-0.3) (-0.3,-0.3)};
    \fill[gray!30] plot[smooth cycle,tension=0.8] coordinates {(2.6,-0.3) (3.0,0.9) (3.6,1.0) (3.9,0.3) (3.7,-0.3)};
  \end{scope}
  \draw[thick] (0,0) rectangle (7,4);
  \node at (0.35,3.65) {$D$};
  \node at (7.5,3.4) {$D^c$};
  \node[font=\footnotesize] at (6.3,3.55) {$S_b^{\circ}(D)$};
  \foreach \px/\py in {1.6/2.0,1.9/2.2,2.1/1.9,2.4/2.3,2.2/2.6,2.7/2.1,2.9/2.5,3.2/2.2,3.5/2.6,3.8/2.4,4.1/2.7,2.5/1.7,1.8/1.7}
     \fill[orange!80!black] (\px,\py) circle (1.4pt);
  \fill (1.6,2.0) circle (2pt) node[below left] {$0$};
  \node[orange!80!black,font=\footnotesize] at (2.4,3.0) {$V_b(D)$};
  \draw[ultra thick,red!80!black] (4.1,2.7) -- (5.05,3.25);
  \fill[red!80!black] (5.05,3.25) circle (1.9pt);
  \node[red!80!black,font=\footnotesize,above] at (4.9,3.35) {contact};
  \draw[thick,blue!70!black] (5.05,3.25) -- (5.6,3.1) -- (6.1,2.75) -- (6.6,2.6) -- (7,2.55);
  \draw[thick,blue!70!black,->] (7,2.55) -- (7.6,2.5);
  \node[blue!70!black,font=\footnotesize,below] at (5.9,2.55) {labels $\le p_c+b$};
  \node[font=\footnotesize,align=left] at (2.2,0.95) {heavy exits\\ only from here};
  \draw[->,font=\footnotesize] (2.2,1.25) -- (2.3,1.65);
\end{tikzpicture}
\caption{
The box is $D$, the gray zone is $S_b^{\circ}(D)$, and the red path is the first contact from $V_b(D)$ to $S_b^{\circ}(D)$, leading to $D^c$ along the blue path with labels $\le p_c+b$.}
\label{fig:weak-exit}
\end{figure}

By definition of $S_b^{\circ}(D)$, if an invasion enters it, then before it leaves $D$ all the edges it uses will have labels $\le p_c+b$, and will stay within $S_b^{\circ}(D)$. See Figure~\ref{fig:weak-exit}.

Recall the law $\PP^D$ from Definition \ref{def:weak-exit}.
Write
\[
f_b^D(z):=\PP^D(z\in V_b(D)),
\]
\[
a_b^D(z):=\mathbb P^D(\text{the invasion reaches }z\in D\text{ along an interior edge of label}>p_c+b).
\]
By convention, set $a_b^D(0):=0$ and $a_b^D(z):=f^D_b(z):=0$ for $z\not\in D$.

For $z\in D$, under the weak-exit law $\mathbb P^D$, denote
\[
M_D(z):=\begin{cases}
\text{the largest label accepted strictly after the discovery of $z$,}\\
\text{up to and including the exit edge,}&z\text{ is visited},\\
p_c,&z\text{ is never visited}.
\end{cases}
\]
Then it is not hard to see that
\[
 f_b^D(z)=\PP^D\big(M_D(z)>p_c+b\big).
\]

Take $b_{\max}>0$ so that
\begin{align}\label{eq:bmax}
3b_{\max}/2<p_c,\quad p_c+2b_{\max}<1.
\end{align}
The exploration and transfer
bounds hold throughout $0<b\le b_{\max}$.
\footnote{For the reader's convenience we record the related thresholds
$h_0\le b_{\max}$ (Lemma~\ref{lem:local-tests}) and $0<b_*\le h_0$
(Section~\ref{sec:sharp-exit}); all three are independent of $D$.}

Write $\delta_0$ for the unit mass at the origin, recall that $R$ is the interaction
range in our model $G_d(R)$, denote
\[
 \one_R(z):=\one_{\{0<\|z\|_1\le R\}},\quad
 K_\ell(z):=k_2(z)\one_{B(0,3\ell)}(z),\quad
 \varphi_\ell(z):=\ell^{-d}\one_{B(0,3\ell)}(z).
\]
The next lemma uses these kernels, together with the following slightly modified viewpoint on Prim's algorithm.
\begin{definition}\label{def:entrance_cluster}
Under $\PP^D$, if ($z=0$ or) at some time $z$ is invaded before exiting $D$ through an edge with label $>p_c$, we say the arrival at $z\in D$ is an \emph{entrance}.

On arriving $z$, denote by
\emph{history} $\mathcal H_z$ the $\sigma$-field generated by the visited set, the winning edges with their labels, and the vertices tested before this time.
At this instant, we perform a \emph{test} by taking
$C_z:=\clu_z(p_c;G_d(R)-E(\mathcal H_z))$, where $E(\mathcal H_z)$ is the set of
edges whose labels were compared before this arrival; these are the vertices
joined to $z$ by $p_c$-open paths untouched by $\mathcal H_z$. In particular, $z\in C_z$.
So we are now viewing the invasion progress cluster by cluster, instead of point by point.
\end{definition}

\begin{lemma}\label{lem:exploration}
For $0<b\le b_{\max}$, we have that
\begin{align}
 g_D&\le Ck_2*(\delta_0+a_0^D), \label{eq:g}\\
 a_b^D-a_{2b}^D&\le Cb \one_R*f_b^D. \label{eq:bins-final}
\end{align}
Moreover, for every integer $2R+2\le\ell\le \tfrac12(c_{\rm cube}/b)^{1/2}$,
\begin{align}
 f_b^D&\le C K_\ell*(\delta_0+a_b^D)+C\varphi_\ell*f_b^D. \label{eq:face}
\end{align}
The constants are uniform in $D$.
\end{lemma}

\begin{proof}
\step{Proof of \eqref{eq:g}}
The labels accepted by the invasion are strictly increasing, so every
edge that was inspected before the arrival at $z$ and is still in the frontier carries a
label larger than that of the arrival therefore larger than $p_c$, and every edge leaving
$C_z$ that does not belong to $E(\mathcal H_z)$ carries a label $>p_c$ by the definition of
$\clu_z(p_c;\cdot)$. Consequently no other entrance and no exit of $D$ occurs before $C_z$
is fully invaded.
Then Lemma~\ref{lem:cond-product} with $A=C_z$ and $f(e)=p_c$ implies that the remaining edges keep their original law.
By Definition \ref{def:entrance_cluster} and \MF, we have
\[
 \PP^D\big(y\in C_z\mid \mathcal H_z\big)\le
 \PP_{p_c}\big(z\leftrightarrow y\text{ in }D\big)
 \le\tau_{p_c}(y-z)\le Ck_2(y-z).
\]
An entrance at $z\ne0$ is through an edge in $D$ with label $>p_c$, so the expected number of entrances at $z$ is $a_0^D(z)$.  Summing over $z$, we have
\[
 g_D(y)\le C\sum_{z}\big(\delta_0(z)+a_0^D(z)\big)k_2(y-z)
 =C\big[k_2*(\delta_0+a_0^D)\big](y).
\]

\step{Proof of \eqref{eq:bins-final}} For an
oriented interior edge $e=(u,z)$, let $A_e:=\{u\text{ is visited before }z,\
u\in V_b(D)\}$. Given $L_e>p_c+b$, the edge $e$ has label $>p_c+b$ at level $p_c+b$
and $e$ is inspected only after an endpoint is visited, so $\one_{A_e}$
depends only on the remaining labels. Together with the fact that $L_e\sim\mathtt{Unif}[p_c+b,1]$
conditionally on $L_e>p_c+b$, we have
\[
 \PP^D(A_e,\ p_c+b<L_e\le p_c+2b)
 =\frac{b}{1-p_c-b}\,\PP^D(A_e,\ L_e>p_c+b).
\]
Selection from $u$ to $z$ with label $>p_c+b$ forces $A_e$, so
\[
 \PP^D(e\text{ is the edge used to invade }z,\ p_c+b<L_e\le p_c+2b)
 \le\frac{b}{1-p_c-b}f_b^D(u)\le Cb\,f_b^D(u),
\]
using $\PP^D(A_e)\le f_b^D(u)$ and $1-p_c-b\ge1-p_c-b_{\max}>0$.
Summing over all possible vertices $u\sim z$ from which the invasion enters $z$, we have
\eqref{eq:bins-final}.

\step{Proof of \eqref{eq:face}} Fix $y\in D$, $\ell'\in[\ell,2\ell]$,
and condition on $S_b(D)$. Run test as in Definition \ref{def:entrance_cluster} for each new entrance $z$ and define
\[
C_z^{(b)}:=\clu_z\big(p_c+b;\,D\cap(B(y,\ell')\setminus S_b(D))\big).
\]
By Lemma~\ref{lem:cond-product} with $A:=C_z^{(b)}$ and $f(e)=p_c+b$, the remaining labels keep their i.i.d. law. An entrance $z\ne0$ is the far endpoint of an edge with label $>p_c+b$, since an
open entering edge would put the parent (the vertex from which an edge first invade $z$) in the same cluster. By Lemma~\ref{lem:local},
\[
 \PP^D\big(y\in C_z^{(b)}\big)\le
 \begin{cases}
  Ck_2(y-z), & z\notin\partial_R B(y,\ell'),\\[2pt]
  C_R\ell^{1-d}, & z\in\partial_R B(y,\ell').
 \end{cases}
\]
So
\[
 f_b^D(y)\le C[K_\ell*(\delta_0+a_b^D)](y)
  +C_R\ell^{1-d}\sum_{z\in\partial_R B(y,\ell')} f_b^D(z),
\]
and \eqref{eq:face} follows by averaging over $\ell'$, since each $z$ lies
in $\partial_R B(y,\ell')$ for at most $R$ values of $\ell'$.

\end{proof}

To prove the upper bound in Section \ref{sec:sharp-exit}, we shall need the following quantity
\begin{align}\label{eq:mass-identity}
\sum_{z\in D} f_b^D(z)=\sum_{z\in D}\mathbb E[\mathbf 1_{z\in V_b(D)}]=\mathbb E[X_b(D)].
\end{align}
Sections~\ref{sec:capacity}--\ref{sec:mass}
will control $\mathbb E[X_b(D)]$ through capacity, and Section~\ref{sec:sharp-radius}
will discuss its behavior with respect to the origin.

\section{Capacity and before-contact estimates}\label{sec:capacity}

\subsection{Capacity and a fixed set estimate}

For a finite nonempty set $U$, define its capacity (with respect to $k_2$) as
\[
 \capacity(U):=\sup_{\mu\text{ is a measure supported on }U}\big\{\mu(U):\ \
                         (k_2*\mu)(x)\le1,\ \forall x\big\}.
\]
It is standard that
\begin{equation}\label{eq:count-cap}
 \capacity(U)\cdot \displaystyle\max_{y\in U}\sum_{z\in U} k_2(y-z)\ge {2^{2-d}|U|}.
\end{equation}

\begin{lemma}\label{lem:soft-far-hit}
Consider the critical percolation on $G_d(R)$, i.e. we say an edge is open if its label $<p_c(G_d(R))$.

Fix a finite nonempty set $U$,
for edges connecting $U$ and $U^c$, independently mark each edge with probability $\delta$ (i.e. take an auxiliary $\delta$-percolation on these edges independent of everything else).

For $z\not\in U$ its cluster in $U^c$ (only open edges are used) is
$\clu_z(p_c;U^c)$, and write
\[
\mathcal H(z):=\{\clu_z(p_c;U^c) \text{ meets a }\delta\text{-marked edge}\},
\]
then
\[
 \liminf_{|z|\to\infty}
  \frac{\mathbb P(\mathcal H(z))}{k_2(z)}
 \ge c\frac{\delta\capacity(U)}{1+\delta\capacity(U)^{2/(d-2)}},
\]
where $c$ depends only on the dimension and the fixed interaction range.
\end{lemma}

\begin{proof}
By definition of capacity, we can take $\mu$ supported on $U$ such that
\begin{equation}\label{eq:sfh-mu}
 \mu(U)=\capacity(U),\qquad (k_2*\mu)(w)\le1\quad\text{for every }w\in\Z^d.
\end{equation}
By \MF, we also have
\[\tau_{p_c}*\mu\le Ck_2*\mu\le C.\]

Denote
\begin{equation}\label{eq:sfh-YZ}
\begin{aligned}
  N&:=\text{number of edges between }\clu_z(p_c;U^c)\text{ and }U,\\
  Y&:=\sum_{y\in U} \mu(y){\bf1}_{\{z\leftrightarrow y\}},
  \qquad Z:=\mathbb E\big[Y\mid \clu_z(p_c;U^c)\big],
\end{aligned}
\end{equation}
where the connections in $Y$ use open paths on the whole
lattice. By definition, conditional on the vertex set of $\clu_z(p_c;U^c)$, all its bonds from
$\clu_z(p_c;U^c)$ to $U^c\setminus \clu_z(p_c;U^c)$ are closed, all other bonds
are independent and keep their original law.

On the event $\{z\leftrightarrow y\}$ for $y\in U,z\not\in U$, a simple open path $z\rightarrow y$ has a last exit $(v,w)$
from $\clu_z(p_c;U^c)$, with $v\in\clu_z(p_c;U^c)$ and $w\in U$. The suffix after
$w$ (path from $w$ to $y$ that stays outside $\clu_z(p_c;U^c)$) lies in $\clu_z(p_c;U^c)^c$, and given $\clu_z(p_c;U^c)$ the edge $vw$ and the
suffix are independent.
By union bounds and \eqref{eq:sfh-mu}, $Z$ is controlled by $N$ via
\begin{equation}\label{eq:sfh-ZN}
 Z\le p_c\sum_{\substack{v\in \clu_z(p_c;U^c),\,w\in U\\ v\sim w}}(\tau_{p_c}*\mu)(w)
 \le C\sum_{\substack{v\in \clu_z(p_c;U^c),\,w\in U\\ v\sim w}} (k_2*\mu)(w)\le C N.
\end{equation}

Take expectations for $Y,Z$, by \MF{} we have
\begin{equation}\label{eq:sfh-first}
 \mathbb E[Z]=\mathbb E[Y]=(\tau_{p_c}*\mu)(z)\asymp (k_2*\mu)(z)
 \asymp \capacity(U)\, k_2(z)\qquad\big(|z|\ge 2\max_{u\in U}|u|+1\big),
\end{equation}
where the last comparison holds because $|z-u|$ and $|z|$ differ by at most
a factor 2 for every $u\in U$, and the constants in $\asymp$ are uniform in $U$.

Moreover, by Jensen's inequality, $\mathbb E[Z^2]\le\mathbb E[Y^2]$. On $\{z\leftrightarrow y\}\cap\{z\leftrightarrow y'\}$ with $y,y'\in U$ and
$y\ne y'$, denote by $w$ the branching point. By BK inequality on the subtree induced by $(z,y,y';w)$,
\begin{equation}\label{eq:sfh-second}
 \mathbb E[Z^2]\le \mathbb E[Y^2]
 \le \sum_w \tau_{p_c}(z-w)(\tau_{p_c}*\mu)(w)^2
 \le C\sum_w k_2(z-w)(k_2*\mu)(w)^2.
\end{equation}

Moreover, observe that for each finite set $A$,
\[
 \sum_{w\in A}(k_2*\mu)(w)=\sum_{u}\mu(u)\sum_{w\in A}k_2(w-u)
 \le C\capacity(U)|A|^{2/d}.
\]
For $s>0$ and $A=\{w:(k_2*\mu)(w)>s\}$, the left side exceeds $s|A|$, so
\[
 |\{w:(k_2*\mu)(w)>s\}|\le\Big(\frac{C\capacity(U)}{s}\Big)^{d/(d-2)}.
\]
Since $k_2*\mu\le1$, integrating against $2s\,ds$ over $0<s<1$ gives
\begin{equation}\label{eq:sfh-L2}
 \sum_w (k_2*\mu)(w)^2=\int_0^1 2s\,|\{k_2*\mu>s\}|\,ds
 \le C\capacity(U)^{d/(d-2)}\int_0^1 s^{1-d/(d-2)}\,ds
 \le C'\capacity(U)^{d/(d-2)},
\end{equation}
where the last integral is finite because $d>4$.

Split the sum in \eqref{eq:sfh-second} at $|z-w|=|z|/2$. If
$|z-w|\ge|z|/2$, then $k_2(z-w)\le Ck_2(z)$, and \eqref{eq:sfh-L2}
bounds the sum over $|z-w|\ge|z|/2$ by $Ck_2(z)\capacity(U)^{d/(d-2)}$. If $|z-w|<|z|/2$ and
$|z|$ is large, then $|w|\ge|z|/2$, so $(k_2*\mu)(w)=O_U(|z|^{2-d})$;
since $\sum_{|v|\le s}k_2(v)\le C(1+s)^2$, the sum over $|z-w|<|z|/2$ contributes
$O_U((1+|z|)^{6-2d})=o_U(k_2(z))$. Hence as $|z|\rightarrow\infty$,
\begin{equation}\label{eq:sfh-second-final}
 \mathbb E[Z^2]\le Ck_2(z)\capacity(U)^{d/(d-2)}+o_U(k_2(z)).
\end{equation}

Conditional on $\clu_z(p_c;U^c)$, the marks are independent of everything
else, so $\mathbb P(\mathcal H(z)\mid\clu_z(p_c;U^c))=1-(1-\delta)^N$. For
$x\ge0$, \eqref{eq:sfh-ZN} (with
$C\ge1$) gives
\[
 1-(1-\delta)^N\ge 1-e^{-\delta N}\ge (1-e^{-1})\frac{\delta N}{1+\delta N}
 \ge c\,\frac{\delta Z}{1+\delta Z}.
\]
By Cauchy--Schwarz applied to $\sqrt{Z/(1+\delta Z)}$ and
$\sqrt{Z(1+\delta Z)}$,
\[
 (\mathbb E[Z])^2\le \mathbb E\Big[\frac{Z}{1+\delta Z}\Big]\;
   \big(\mathbb E[Z]+\delta\,\mathbb E[Z^2]\big).
\]
Averaging over $\clu_z(p_c;U^c)$ and combining the last 2 displays,
\[
 \mathbb P(\mathcal H(z))\ge c\delta\,\mathbb E\Big[\frac{Z}{1+\delta Z}\Big]
 \ge c\delta\,\frac{(\mathbb E[Z])^2}{\mathbb E[Z]+\delta\mathbb E[Z^2]}.
\]
Put \eqref{eq:sfh-first} and \eqref{eq:sfh-second-final} into this equation and divide by $k_2$, we have
\[
 \frac{\mathbb P(\mathcal H(z))}{k_2(z)}
 \ge \frac{c\,\delta\,\capacity(U)}{1+C\delta\,\capacity(U)^{2/(d-2)}+o_U(1)} ,
\]
which proves the lemma by taking $|z|\to\infty$.
\end{proof}

\subsection{Escape from a fixed set}\label{sec:transfer}
Recall the setting of Definition~\ref{def:weak-exit}.
A large cluster (under $\mathbb P^D$) is unlikely to have large capacity while avoiding $S_b(D)$.
We quantify this by using the idea of H\"aggstr\"om, Peres and Schonmann
\cite[proof of Proposition~3.1]{HPS}. In the rest of this section, fix $0<b\le b_{\max}$. For disjoint sets $A,B$, denote by $E(A,B)$
the set of edges between them, and define
\[
 \gamma:=\frac{2}{d-2}.
\]

\begin{lemma}\label{lem:reference-exits}
Let $U\subseteq W$ be nonempty finite sets.
We introduce an independent percolation system $\mathbb P_{\varpi}$, where each edge $e=(u,v)$ is open with probability $\varpi_e=\varpi_{uv}$ independent of everything else, and
\[
\varpi_{uv}:=\begin{cases}
 p_c,&u,v\not\in U,\\
 0,&u,v\in U,\\
 b,&\text{otherwise}.
\end{cases}
\]
Write
\[
 \Phi(U,W):=
 \sum_{\substack{u\in W,\,v\notin W\\u\sim v}}
 \varpi_{uv}\,\PP_\varpi(U\leftrightarrow u\text{ in }W).
\]
For $z\notin W$,
\begin{align}\label{eq:first_e}
 \PP_\varpi(U\leftrightarrow z)\le
 \sum_{\substack{u\in W,\,v\notin W\\u\sim v}}
 \PP_\varpi(U\leftrightarrow u\text{ in }W)\,\varpi_{uv}\,\tau_{p_c}(z-v).
\end{align}
Moreover,
\begin{align}\label{eq:510}
 \Phi(U,W)\ge c\,\frac{b\capacity(U)}{1+b\capacity(U)^\gamma}.
\end{align}
\end{lemma}
\begin{proof}
Under the event $U\leftrightarrow z$, take a simple open path from $U$ to $z$. Since $z\not\in W\supseteq U$, we can take the first edge leaving $W$ by $uv$.
This edge cuts the path into $3$ segments. Applying the BK
inequality, we have
\begin{align*}
 \PP_\varpi\big(U\leftrightarrow z,\ uv\text{ is the first exit}\big)
 &\le \PP_\varpi(U\leftrightarrow u\text{ in }W)\,\varpi_{uv}\,\PP_\varpi(v\leftrightarrow z)
 &&\text{(BK)},\\
 &\le \PP_\varpi(U\leftrightarrow u\text{ in }W)\,\varpi_{uv}\,\tau_{p_c}(z-v)
 &&(\varpi_e\le p_c).
\end{align*}
Summing over the possible exit edges $uv$ proves \eqref{eq:first_e}.

With $\clu_z(p_c;U^c)$ as in Lemma~\ref{lem:soft-far-hit}, we have
\[
 \{U\leftrightarrow z\}=\big\{\clu_z(p_c;U^c)\ \text{meets a }b\text{-marked edge}\big\},
\]
which is the event
$\mathcal H(z)$ of Lemma~\ref{lem:soft-far-hit} at $\delta=b$. Therefore,
\begin{align}\label{eq:second_c}
 \liminf_{|z|\to\infty}\frac{\PP_\varpi(U\leftrightarrow z)}{k_2(z)}
 \ \ge\ c\,\frac{b\capacity(U)}{1+b\capacity(U)^{\gamma}}.
\end{align}
For $W$ fixed, $v$ on its outer boundary, and $|z|$ large enough,
\MF{} gives $\tau_{p_c}(z-v)\le Ck_2(z)$ with a constant
independent of $W$.
Combining this with \eqref{eq:first_e} and \eqref{eq:second_c}, we have
\[
 c\,\frac{b\capacity(U)}{1+b\capacity(U)^{\gamma}}
 \ \le\ \liminf_{|z|\to\infty}\frac{\PP_\varpi(U\leftrightarrow z)}{k_2(z)}
 \ \le\ C\,\Phi(U,W).
\]
\end{proof}

For any $\varnothing\ne U\subseteq D$, write
\[
 S_{b/2}^{(-U)}(D):=D^c\cup\setof{x\in D\setminus U}{\text{ there is a path }x\rightarrow D^c\text{ avoiding }U\text{ with all labels}\le p_c+b/2},
\]
\[
 K_U:=|E(U,S_{b/2}^{(-U)}(D))|.
\]

To interpolate between the critical and the near-critical targets, for $0\le s\le b/2$, define
\[\Psi_U(s):=\PP_s(U\not\leftrightarrow D^c),\]
where $\PP_s$ denotes the
product measure under which each edge $e$ incident to $D$ is open
independently with probability
\[
 p_e(s):=\begin{cases}
  p_c+s, & e\text{ has both endpoints in }D\setminus U,\\
  s/(1-p_c), & e\text{ joins }D\setminus U\text{ to }D^c,\\
  b+s, & e\text{ has exactly 1 endpoint in }U,\\
  0, & e\text{ has both endpoints in }U.
 \end{cases}
\]

\begin{lemma}\label{lem:weak-escape}
For every nonempty $U\subseteq D$ and $0<s<b/2$,
\begin{align}\label{eq:ru}
 -\Psi_U'(s)\ge c\,\frac{b\capacity(U)}{1+b\capacity(U)^\gamma}\,\Psi_U(s).
\end{align}
Consequently,
\begin{equation}\label{eq:weak-escape}
 \E\big[(1-3b/2)^{K_U}\big]=\Psi_U(b/2)\le
 \exp\!\left[-c\,\frac{b^2\capacity(U)}{1+b\capacity(U)^\gamma}\right].
\end{equation}
For each integer $k\ge1$,
\[
 \PP(K_U<k)\le
 \exp\!\left[Cbk-c\,\frac{b^2\capacity(U)}{1+b\capacity(U)^\gamma}\right].
\]
\end{lemma}
\begin{proof}

The event $\{U\leftrightarrow D^c\}$ depends only on the
finitely many bonds incident to $D$, so its $\PP_s$-probability is a finite
polynomial in $s$. With all other bonds fixed, opening a closed bond $e$
changes the indicator of $\{U\leftrightarrow D^c\}$ by $\one\{e\text{ is pivotal}\}$.
Differentiate with respect to $s$, we have (see also \cite[Proof of Lemma~2.1]{DCT})
\[
 -\Psi_U'(s)=\sum_{e:\,p'_e(s)>0}\frac{p'_e(s)}{1-p_e(s)}
       \PP_s(e\text{ is closed and pivotal for }U\leftrightarrow D^c).
\]

Let $W:=\setof{v\in D}{v\text{ is not connected to }D^c}.$ On the event
$\{U\not\leftrightarrow D^c\}$, it is clear that $W\supseteq U$. Given $W$ and the states of the
bonds not contained in $W$, we observe that
\begin{itemize}
\item Bonds between $W$ and $W^c$ are closed.
\item Every vertex
of $W^c\cap D$ reaches $D^c$.
\item Bonds inside $W$ keep the law $\PP_s$.
\end{itemize}
Therefore, a
closed bond $uv$ with $u\in W$, $v\notin W$ can be pivotal only if $U\leftrightarrow u$ inside $W$. The state of $uv$ is independent of this
event, so its term in Russo's formula is $p_e'(s)\PP_s(U\leftrightarrow u\text{ in }W)$, the factor $1-p_e(s)$ cancelling. Therefore,
\begin{align}
 -\Psi_U'(s)
 \ \ge\ \sum_{\substack{u\in W,\,v\notin W\\ u\sim v}}
   \PP_s\big(U\leftrightarrow u\text{ in }W\big)\,\varpi_{uv}
 \ \ge\ \Phi(U,W).\label{eq:rus}
\end{align}
Apply \eqref{eq:510}, and we obtain \eqref{eq:ru}.

At $s=b/2$, we have
\[
p_e(b/2)=\begin{cases}
\PP(L_e\le p_c+b/2),&\text{ both endpoints of $e$ are outside $U$},\\
3b/2,&\text{ exactly one endpoint of $e$ is in $U$}
\end{cases}.
\]
Therefore
\[
 \big(\text{the }D^c\text{-cluster of }D\setminus U\text{ under }\PP_{b/2}\big)
 \ \overset{d}{=}\ S_{b/2}^{(-U)}(D).
\]
A path from $U$ to $D^c$ leaves $U$ for the last time through an edge
of $E(U,S_{b/2}^{(-U)}(D))$, so
\[
 \{U\leftrightarrow D^c\}=\big\{\text{at least 1 of those }K_U\text{ edges is open}\big\}.
\]
Conditionally on $S_{b/2}^{(-U)}(D)$, these edges are independent with probability
$3b/2$, hence
\[
 \PP_{b/2}(U\not\leftrightarrow D^c)=\E\big[(1-3b/2)^{K_U}\big],
\]
which is the first part of \eqref{eq:weak-escape}.
Integrating the differential inequality for $\log\Psi_U$ over $[0,b/2]$ and using
$\Psi_U(0)\le1$ gives
\[
 \Psi_U(b/2)\le\Psi_U(0)\exp\!\left[-\frac b2\,c\,\frac{b\capacity(U)}{1+b\capacity(U)^\gamma}\right]
 \le\exp\!\left[-\frac c2\,\frac{b^2\capacity(U)}{1+b\capacity(U)^\gamma}\right],
\]
which gives the upper bound in \eqref{eq:weak-escape}. Finally, for $b\le b_{\max}$,
$\one_{\{K_U<k\}}\le(1-3b/2)^{-k}(1-3b/2)^{K_U}$ and
$-\log(1-3b/2)\le Cb$ for $b\le b_{\max}$, and the conclusion follows by taking expectation.
\end{proof}

\subsection{Reduction to a fixed vertex set}

\begin{definition}\label{def:retain}
Fix $n\ge1$. Write
\[\mathcal R_n:=\{
\text{the first $n$ vertices of the invasion lie in } D\},\]
and write $U_n$ for the set of these vertices.

In particular, on $\{X_b(D)\ge n\}$, the set $U_n$ exists and is disjoint
from $S_{b/2}(D)$ (Definition~\ref{def:first-contact}), and we define
\[J_n:=|E(U_n,S_{b/2}(D))|.\]
\end{definition}

\begin{lemma}\label{lem:target-many-edges}
For each integer $k\ge1$,
\[
 \PP\big(X_b(D)\ge n,\ J_n\ge k\big)\le
               \left(\frac{1-p_c-b}{1-p_c-b/2}\right)^k.
\]
\end{lemma}
\begin{proof}
For each set $A$, the event $S_{b/2}(D)=A$ means
\begin{itemize}
\item for every $x\in A\cap D$, $x\leftrightarrow D^c\text{ inside }A$ at level $p_c+b/2$, which we denote by $\mathcal E_A$;
\item for every $e\in E(D\setminus A,\,A)$, $L_e>p_c+b/2$.
\end{itemize}
The law of edge labels not entirely in $A$ is given by
Lemma~\ref{lem:cond-product} with $f(e)=p_c+b/2$.

Run invasion with $A$ deleted, using only the labels inside $D\setminus A$.
On $X_b(D)\ge n$, let $U^{\rm del}$ be
the first $n$ vertices among this run.
Observe that $U^{\rm del}$ coincides with the $n$ vertices of the actual invasion. Every edge from $U^{\rm del}$ to $A$ must then have label $>p_c+b$, because otherwise the edge followed by the $(p_c+b/2)$-open route in $A$ would put its initial
vertex in $S_b(D)$. Given $A$ and the deleted run, the probability of
these events is $((1-p_c-b)/(1-p_c-b/2))^{|E(U^{\rm del},A)|}$. Restrict to
$|E(U^{\rm del},A)|\ge k$ and average yields the conclusion.
\end{proof}

\begin{lemma}\label{lem:target-few-edges}
For a deterministic nonempty $U\subseteq D$, write $\psi_k(U):=\PP(K_U<k)$.
Then
\[
 \PP\big(X_b(D)\ge n,\ J_n<k\big)
 \le \E\big[\one_{\mathcal R_n}\psi_k(U_n)\big],\quad\forall k\ge 1.
\]
\end{lemma}
\begin{proof}
On $\mathcal R_n$, $U_n$ has cardinality $n$ and contains the origin. Fix any deterministic $n$-site set
$U\subseteq D$ containing the origin,
let $A_U:=\mathcal R_n\cap\{U_n=U\}$. Then this event only uses labels of edges
incident to $U$.
Moreover, notice that $K_U$ is determined by labels with both endpoints outside
$U$, $A_U$ and $K_U$ are independent.

On $\{X_b(D)\ge n\}\cap A_U$, the set $U$ avoids $S_{b/2}(D)$.
Every vertex along a $(p_c+b/2)$-open path to $D^c$ belongs to $S_{b/2}(D)$.
This path avoids $U$, so
$S_{b/2}^{(-U)}(D)=S_{b/2}(D)$ on $\{X_b(D)\ge n\}\cap A_U$, hence $J_n=K_U$.
Summing over all possible $U$, we conclude that
\begin{align*}
 \PP\big(X_b(D)\ge n,\ J_n<k\big)
 \le&\sum_U\PP(A_U,\ K_U<k)\\
 =&\sum_U\PP(A_U)\psi_k(U)
=\sum_U\PP(\mathcal R_n,\,U_n=U)\psi_k(U)
=\E\big[\one_{\mathcal R_n}\psi_k(U_n)\big].
\end{align*}
\end{proof}

\begin{proposition}\label{prop:seg-transfer}
For every integer $n\ge1$, $M>0$ and $0<b\le b_{\max}$,
\begin{equation}\label{eq:transfer}
 \PP(X_b(D)\ge n)\le
 C\exp\!\left[-c\min\{b^2M,bM^{1-\gamma}\}\right]
 +\PP(\mathcal R_n,\ \capacity(U_n)<M).
\end{equation}
\end{proposition}
\begin{proof}
Set $\Lambda_M:=b^2M/(1+bM^\gamma)$. The map
$v\mapsto b^2v/(1+bv^\gamma)$ is increasing on $(0,\infty)$ because
$0<\gamma<1$.

Since $(1-p_c-b)/(1-p_c-b/2)=1-\frac{b}{2(1-p_c-b/2)}$,
Lemma~\ref{lem:target-many-edges} gives
\[\PP(X_b(D)\ge n,\ J_n\ge k)\le e^{-bk/2}.\]
By Lemma~\ref{lem:target-few-edges},
\begin{align*}
\PP(X_b(D)\ge n,\ J_n<k)
\le \E\big[\one_{\mathcal R_n}\psi_k(U_n)\big]
\le \PP(\mathcal R_n,\ \capacity(U_n)<M)+
\E\big[\one_{\mathcal R_n}\psi_k(U_n)\one_{\mathtt{Cap}(U_n)\ge M}\big]
\end{align*}
By
Lemma~\ref{lem:weak-escape}, in the second term we have $\psi_k(U_n)\le e^{Cbk-c\Lambda_M}$. Combine the estimates above, we have
\begin{equation}\label{eq:transfer-split}
 \PP(X_b(D)\ge n)\le e^{-bk/2}+e^{Cbk-c\Lambda_M}
 +\PP(\mathcal R_n,\ \capacity(U_n)<M).
\end{equation}

Choose $\varepsilon>0$ such that $C\varepsilon\le c/2$, and put
$k:=\lceil\varepsilon\Lambda_M/b\rceil$. Both exponential terms in
\eqref{eq:transfer-split} are therefore at most $C'e^{-c'\Lambda_M}$. Notice that
\[
 \Lambda_M=\frac{b^2M}{1+bM^\gamma}\ \ge\ \tfrac12\min\{b^2M,\ bM^{1-\gamma}\},
\]
we have \eqref{eq:transfer}.
\end{proof}

\section{Mass before contact}\label{sec:mass}
Recall $X_b(D)$ used in \eqref{eq:mass-identity}, and $U_n$ from Definition \ref{def:retain}. This section aims to control their behavior.
We recall $S_b^{\circ}(D)=S_b(D)\cap D$ from Definition~\ref{def:first-contact}, the set of vertices of $D$ that reach $D^c$ at level $p_c+b$.

\subsection{Density of the vertices connected to the target}
Recall that $B(x,r)$ is the ball of radius $r$ in the $\ell^\infty$ norm. Denote
\[
\pi_p(m):=\mathbb P\big(\clu_x(p;\Z^d)\text{ reaches }\partial_R B(x,m)\big).
\]
Fix a level $h>0$, a vertex
$x\in\Z^d$ and integers $r,L$ with $1\le r\le L/4$. Write
\[
T:=D\cap B(x,L).
\]
Call the edges from $T$ to $D^c$ \emph{terminal} edges. By
Definition~\ref{def:weak-exit}, a terminal edge has label $\mathtt{Unif}[p_c,1]$, hence
$\PP^D(L_e<p_c+h)=h/(1-p_c)$. For $z\in B(x,r)\cap D$,
let
\begin{equation}
\begin{aligned}\label{eq:Az}
A_z(h,L):=&\braces{\clu_z(p_c+h;T) \text{ meets }\partial_R B(x,L)}\\
&\cup\braces{\clu_z(p_c+h;T) \text{ is incident to a $(p_c+h)$-open terminal edge}}.
\end{aligned}
\end{equation}
Then \[S_h^{\circ}(D)\cap B(x,r)\subseteq\{z\in B(x,r)\cap D:\,A_z(h,L)\}.\]

\begin{lemma}\label{lem:local-tests}
There exist $0<h_0\le b_{\max}$ and $c_{\rm arm},C>0$, with $b_{\max}$ as in
\eqref{eq:bmax}, such that for $0<h\le h_0$:
\begin{itemize}
\item For every integer $1\le m\le c_{\rm arm}h^{-1/2}$,
\begin{equation}\label{eq:near-arm}
 \pi_{p_c+h}(m)\le C m^{-2}.
\end{equation}
\item Set $L_h:=\lfloor c_{\rm arm}h^{-1/2}\rfloor$ and $1\le r\le L_h/4$.
Uniformly in $D$ and $x$, for all $z\in B(x,r)\cap D$,
\[
 \PP^D\big(A_z(h,L_h)\big)\le Ch.
\]
\end{itemize}
\end{lemma}

\begin{proof}
Let $c_{\rm arm}\le\frac{1}{2}c_{\rm cube}^{1/2}$ ($c_{\rm cube}$ is in Lemma~\ref{lem:local}) be small, choose $h_0\le b_{\max}$ so that for all $0<h\le h_0$, \[L_h\ge 40(R+1),\quad L_h\asymp h^{-1/2}.\]

For $12R\le m\le L_h$, consider the event \[
\{\clu_x(p_c+h;\Z^d)\text{ reaches }\partial_R B(x,m)\}.\]
Either $\clu_x(p_c;\Z^d)$ reaches $\partial_R B(x,\lfloor m/2\rfloor)$, or a simple $(p_c+h)$-open path from $x$ to $\partial_R B(x,m)$ has a first noncritical edge $uv$ with $u\in B(x,m/2)$ and a $(p_c+h)$-open segment from $v$ to distance at least $\lfloor m/3\rfloor$. Applying the BK inequality, \eqref{eq:arm} and $\sum_{|v|\le m}k_2(v)\le Cm^2$, we have
\begin{align*}
 \pi_{p_c+h}(m)
 &\le \PP_{p_c}\big(x\leftrightarrow\partial_R B(x,\lfloor m/2\rfloor)\big)
   + C h \sum_{u\in B(x,m/2)}\tau_{p_c}(u-x)\,\pi_{p_c+h}(\lfloor m/3\rfloor)\\
 &\le C m^{-2} + C h m^2\,\pi_{p_c+h}(\lfloor m/3\rfloor).
\end{align*}
Let $M_{L_h}:=\max_{1\le m\le L_h} m^2\pi_{p_c+h}(m)$, then
\[
 M_{L_h}\le C_R + C_R h L_h^2 M_{L_h}.
\]
Choosing $c_{\rm arm}$ small enough that $C_R h L_h^2\le C_R c_{\rm arm}^2\le \frac{1}{2}$ yields $M_{L_h}\le 2C_R$, which proves \eqref{eq:near-arm}.

Next, fix $z\in B(x,r)\cap D$ with $r\le L_h/4$. For the first event in \eqref{eq:Az}, any $(p_c+h)$-open path from $z$ to $\partial_R B(x,L_h)$ reaches distance at least $L_h-r-R\ge \lfloor L_h/2\rfloor$ from $z$, so \eqref{eq:near-arm} gives
\[
 \PP^D\big(\clu_z(p_c+h;T)\text{ meets }\partial_R B(x,L_h)\big)
 \le \pi_{p_c+h}(\lfloor L_h/2\rfloor)
 \le C L_h^{-2}
 \le C' h.
\]

For the second event in \eqref{eq:Az}, recall $T=D\cap B(x,L_h)$, and for $w\in T$ and $p\in(0,1)$ define
\[
 \Theta_p^T(w):=\sum_{\substack{v\in T,\,y\in D^c\\ v\sim y}}\tau_p^T(w,v).
\]
By \eqref{eq:pioneer} with $A=D$ and domain monotonicity, $\sup_{w\in T}\Theta_{p_c}^T(w)\le C$. Splitting a simple $(p_c+h)$-open path at its first sprinkled edge and applying BK yields
\begin{align*}
 \Theta_{p_c+h}^T(w)
 &\le \Theta_{p_c}^T(w)
   + C_R h\sum_{u\in T}\tau_{p_c}^T(w,u)\max_{v\in T}\Theta_{p_c+h}^T(v)\\
 &\le C + C_R h L_h^2\max_{v\in T}\Theta_{p_c+h}^T(v).
\end{align*}
Choosing $c_{\rm arm}$ so that $C_R h L_h^2\le\frac{1}{2}$ gives $\sup_{w\in T}\Theta_{p_c+h}^T(w)\le 2C$. Since each terminal edge is $(p_c+h)$-open with probability $\frac{h}{1-p_c}$ independently of the labels in $T$, a union bound gives
\begin{align*}
 &\PP^D\big(\clu_z(p_c+h;T)\text{ is incident to a }(p_c+h)\text{-open terminal edge}\big)\\
 &\qquad\le \frac{h}{1-p_c}\,\E^D\big[\big|E(\clu_z(p_c+h;T),D^c)\big|\big]
 = \frac{h}{1-p_c}\,\Theta_{p_c+h}^T(z)
 \le C h.
\end{align*}
Combining the bounds above in the two cases of \eqref{eq:Az} completes the proof.
\end{proof}

\begin{lemma}\label{lem:target-density}
In the same settings of Lemma~\ref{lem:local-tests}, let
\[
 N_B:=\sum_{z\in B(x,r)\cap D}\one_{A_z(h,L_h)}.
\]
For every $s\ge1$,
\begin{equation}\label{eq:test-count}
 \PP^D\big(N_B>C(s^2r^4+h r^d)\big)\le C r^d e^{-s}.
\end{equation}
In particular, uniformly in $D$ and $x$,
\begin{equation}\label{eq:basin-local}
 \PP^D\big(|S_h^{\circ}(D)\cap B(x,r)|>C(s^2r^4+h r^d)\big)\le C r^d e^{-s}.
\end{equation}
\end{lemma}

\begin{proof}

Fix $y\in B(x,r)\cap D$ and define
\[
 Y_y:=\big|B(x,r)\cap\clu_y(p_c+h;T)\big|.
\]
We claim that for every integer $j\ge1$,
\[
 \E^D[Y_y^j]\le (Cj)^j r^{4j-2}.
\]
Indeed, for the $j$-th moment we need to monitor $j$ distinguished leaves. Write $y_1,\dots,y_j\in B(x,r)\cap D$ for the leaves and $u_1,\dots,u_{j-1}\in T$ for the internal vertices.
binary tree substructures.
Applying BK inequality, we have
\begin{align*}
 \E^D[Y_y^j]
 &\le \sum_{\mathcal T}\ \sum_{y_1,\dots,y_j\in B(x,r)\cap D}\ \sum_{u_1,\dots,u_{j-1}\in T}
   \prod_{uv\in\mathcal T}\tau_{p_c+h}^T(u,v)\\
 &\le C^{2j-1}\sum_{\mathcal T}\ \sum_{y_1,\dots,y_j\in B(x,r)}\ \sum_{u_1,\dots,u_{j-1}\in\Z^d}
   \prod_{uv\in\mathcal T}k_2(u-v),
\end{align*}
where in the last line we use Lemma~\ref{lem:local} to obtain that $\tau_{p_c+h}^T\le Ck_2$ on the corresponding edges.
Define $\psi(w):=(1+|w-x|/r)^{2-d}$, then
\[
 (k_2*\one_{B(x,r)})(u)\le C r^2\psi(u),\qquad
 (k_2*\psi^2)(u)\le C r^2\psi(u).
\]
For the second bound when $|u-x|>2r$, splitting the sum at $|u-v|=|u-x|/2$ and using $\sum_v\psi(v)^2\le C r^d$, we have
\[
 (k_2*\psi^2)(u)
 \le C k_2(u-x)\,r^d + C |u-x|^2\psi(u)^2
 \le C r^2\psi(u),
\]
while for $|u-x|\le 2r$ we sum $\psi^2$ over dyadic shells. Recursing from the leaves to the root (there are at most $4^j j!$ substructures), we have
\[
 \E^D[Y_y^j]
 \le 4^j j!\,C^{2j-1}
 \underbrace{r^{2j}}_{\text{leaf edges}}\underbrace{r^{2j-2}}_{\text{internal edges}}
 \psi(y)
 \le (Cj)^j r^{4j-2}.
\]

By Stirling's formula, there exists $C_0\ge1$ so that $\frac{1}{j!}\E^D[Y_y^j]\le (C_0 r^4)^j$ for every $j\ge1$. Set $t:=(2C_0 r^4)^{-1}\in(0,1/2]$ and $m_s:=4s/t=8C_0 s r^4$, we have
\[
 \E^D\big[(1+t)^{Y_y}\big]
 \le 1+\sum_{j=1}^\infty \frac{t^j}{j!}\E^D[Y_y^j]
 \le 1+\sum_{j=1}^\infty 2^{-j}
 = 2.
\]
By Markov's inequality and the naive bound $\log(1+t)\ge t/2$,
\[
 \PP^D(Y_y>m_s)
 \le 2(1+t)^{-m_s}
 \le 2 e^{-t m_s/2}
 = 2 e^{-2s}.
\]
Define
\[
 \mathcal G:=\big\{|\mathcal K\cap B(x,r)|\le m_s\text{ for every }(p_c+h)\text{-cluster }\mathcal K\text{ in }T\text{ meeting }B(x,r)\big\}.
\]
A union bound over $y\in B(x,r)$ gives $\PP^D(\mathcal G^c)\le C r^d e^{-2s}$.

As for $N_B^k$, we expand it into ordered $k$-tuples in $B(x,r)$. Group the indices by $(p_c+h)$-clusters, and take the first index of each cluster as representative.

Given $\mathcal G$, each
cluster has at most $m_s$ sites in $B(x,r)$, so suppose there are $i$ clusters in concern, fixing the representatives for them, there are  at most $m_s^{k-i}$ choices for the other indices.

Since the clusters are disjoint, apply BK and
Lemma~\ref{lem:local-tests}, we have
\[
 \E^D[N_B^k\one_{\mathcal G}]
 \le \sum_{i=1}^k
   \underbrace{\binom{k}{i}k^{k-i}}_{\text{groupings}}\,
   \underbrace{m_s^{k-i}}_{\text{members}}\,
   \underbrace{(Chr^d)^i}_{\text{BK}}
 \le (km_s+Chr^d)^k.
\]

Taking $k:=\lceil s\rceil$ and applying Markov's inequality,
\[
 \PP^D\big(N_B>e(k m_s+C h r^d),\ \mathcal G\big)
 \le \frac{\E^D[N_B^k\one_{\mathcal G}]}{e^k(k m_s+C h r^d)^k}
 \le e^{-s}.
\]
Since $k m_s+C h r^d\le C(s^2r^4+h r^d)$ for $s\ge1$, adding $\PP^D(\mathcal G^c)\le C r^d e^{-2s}$ proves \eqref{eq:test-count}. Then \eqref{eq:basin-local} is immediate by the fact that $S_h^{\circ}(D)\cap B(x,r)\subseteq\{z\in B(x,r)\cap D:A_z(h,L_h)\}$.
\end{proof}

\subsection{Capacity of a typical before-contact set}

We call $t>0$ a \emph{volume exponent} if, for every integer $j\ge1$,
\begin{align}\label{eq:vbd}
 \sup_{\substack{D\subset\Z^d\text{ finite}\\ 0\in D}}\ \sup_{0<b\le h_0} b^{jt}\,\E^D[X_b(D)^j]\le C_{t,j}<\infty.
\end{align}
Since $h_0\le b_{\max}$, \eqref{eq:transfer} holds throughout $0<b\le h_0$.

\begin{lemma}\label{lem:capacity-volume}
Let $A>0$. Suppose that for every $H>0$ there exist $c_H,C_H>0$ such that
\[
 \PP^D\big(\mathcal R_n,\ \capacity(U_n)<c_H n^A\big)\le C_H n^{-H}
\]
uniformly in $n$ and $D$, with $\capacity$ as in
Section~\ref{sec:capacity}. Then $2/A$ is a volume exponent. In particular, $t_0:=\frac{2d}{d-2}$ is a volume exponent.
\end{lemma}

\begin{proof}
By Proposition~\ref{prop:seg-transfer} with $M=c_H n^A$, we have
\[
 \PP^D\big(X_b(D)\ge n\big)
 \le C_H n^{-H} + C\exp\!\big[-c_H\min\{b^2 n^A,\ b n^{A(1-\gamma)}\}\big].
\]
Bound the exponential by the sum of the two separate exponentials, multiply by $j n^{j-1}$ and summ over $n$, we have
\[
 \E^D\big[X_b(D)^j\big]
 \le C_{j,H}\big(1+b^{-2j/A}+b^{-j/(A(1-\gamma))}\big).
\]
Since $\gamma=\frac{2}{d-2}<\frac{1}{2}$ for $d>6$, we have $\frac{1}{A(1-\gamma)}<\frac{2}{A}$, so $2/A$ is a volume exponent.

For $t_0=\frac{2d}{d-2}$, observe that for any $n$-vertex set $U$, the sum of the $n$ largest values of $k_2$ is at most $C n^{2/d}$. By \eqref{eq:count-cap},
\[
 \capacity(U)\ge \frac{2^{2-d}n}{C n^{2/d}} = c n^{(d-2)/d},
\]
so taking $A=\frac{d-2}{d}$ shows that $t_0$ is a volume exponent.
\end{proof}

\subsection{Flagged cubes along a connected set}

{
Later (in Lemma~\ref{lem:seg-energy}), we shall need estimates of the form
``a big region is divided into cubes, each carries a bad event with small probability''. To control the overall bad event, a union bound over all the
cubes is clearly too crude. In this section, we solve the problem by showing that, the actual relevant cubes can be reduced to those visited by ``a random walk'', which significantly reduces the amount of bad events to control.
}

\begin{lemma}\label{lem:flagged-cubes}
Take $r\ge 1$ and define $Q_i:=r i+\{0,\dots,r-1\}^d$. Suppose each cube $Q_i$ carries an event (its \emph{flag}) such that:
\begin{enumerate}
\item the flag of $Q_i$ is determined by the labels of edges with both endpoints in the local area $B(ri,C_*r^d)$;
\item the flags have small probability, $\PP(Q_i\text{ is flagged})\le C_*r^d\exp(-c_*r^{1/4})$.
\end{enumerate}
Fix $\nu>d+3$ and $\xi>\nu+d(d-1)+3$. Then there exist parameters $r_0,c'>0$ (uniform in $n$ and the choice of flags) such that for all $r\in [r_0,n^{\frac{1}{2\xi}}]$ and $o\in\Z^d$,
\[
 \PP\big(\exists\text{ connected }U\ni o\text{ with }|U|=n\text{ meeting }>n r^{-\nu}\text{ flagged cubes}\big)
 \le e^{-c'\sqrt n}.
\]
\end{lemma}

\begin{proof}
Color the cube indices $i\in\Z^d$ by their coordinate residues modulo $\lceil 3C_*r^{d-1}\rceil+1$, with a total of $O(r^{d(d-1)})$ colors. This guarantees that cubes of the same color depend on disjoint label areas, and are thus independent.

Take $U\ni o$ to be a connected set with $n$ vertices. If it meets at least $n r^{-\nu}$ flagged cubes, then for $r$ sufficiently large, then there must be one color carrying at least
\[
 N_{\rm fl}:=\lfloor n r^{-\xi}\rfloor
\]
flags. Traverse a spanning tree of $U$, record the first $N_{\rm fl}$ visits to flagged cubes of this color by $i_1,\dots,i_{N_{\rm fl}}$. Since in our $G_d(R)$ model each step travels a distance at most $R$, we have
\[
 \sum_{j=2}^{N_{\rm fl}}\|i_j-i_{j-1}\|_1
 \le \frac{2Rn}{r}+2d N_{\rm fl}
 \le C_R n.
\]
The cube $i_1$ has to stay within distance $2Rn$ from the origin because traversing the tree has $2n$ steps, thus  at most
\[
 C_R\Big(1+\frac nr\Big)^d\Big(\frac{C_{d,R}n}{N_{\rm fl}}\Big)^{d(N_{\rm fl}-1)}
 \le\Big(\frac{C_{d,R}'n}{N_{\rm fl}}\Big)^{dN_{\rm fl}}
\]
index lists are possible.
We can then conclude by
\begin{align*}
 &\PP\big(\exists\text{ connected }U\ni o\text{ with }|U|=n\text{ meeting }>n r^{-\nu}\text{ flagged cubes}\big)\\
 \le &C r^{d(d-1)}\Big[\Big(\frac{C_{d,R}n}{N_{\rm fl}}\Big)^d C_* r^d e^{-c_*r^{1/4}}\Big]^{N_{\rm fl}}
 \le e^{-c'\sqrt n}.
\end{align*}
\end{proof}

\subsection{Energy of the post-contact vertices}

\begin{lemma}\label{lem:seg-energy}
Let $t>0$ be a volume exponent. Take $0<a<1/t$,
\[
 h:=h_0 n^{-a},\qquad \chi(a):=\frac{2-(d-2)a}{d},\qquad U_n':=U_n\cap S_h^{\circ}(D).
\]
For every $H>0$, there is $C$ not depending on $H$ such that
\[
 \PP^D\Big(\mathcal R_n\cap\Big\{|U_n'|<\frac{n}{2}\ \text{ or }\ \mathcal E_2(U_n')>C n\big(1+C_H(\log(2n))^2 n^{\chi(a)}\big)\Big\}\Big)
 \le C_H n^{-H}.
\]
\end{lemma}

\begin{proof}

By \eqref{eq:vbd} with $j$ chosen so that $j(1-at)>H$,
\[
 \PP^D\Big(X_h(D)>\frac{n}{2}\Big)
 \le \frac{\E^D[X_h(D)^j]}{(n/2)^j}
 \le C_{t,j} n^{-j(1-at)}
 \le C_H n^{-H}.
\]
After the first contact at $S_h(D)$, every subsequent visit from the interior of $D$ lies in $S_h^{\circ}(D)$, so
\[\{X_h(D)\le n/2\}\cap\mathcal R_n\subseteq\{|U_n'|\ge n/2\}.\]

Set $L_h:=\lfloor c_{\rm arm}h^{-1/2}\rfloor$ (constant from Lemma \ref{lem:local-tests}). We claim that, with probability $1-O_H(n^{-H})$, for all $y\in B(0,Rn)$ and all dyadic $1\le r\le 4(R+1)n$,
\begin{equation}\label{eq:local-density-all-scales}
 |S_h^{\circ}(D)\cap B(y,r)|
 \le C_H (\log(2n))^2\,(r^4+h r^d).
\end{equation}
Indeed, by \eqref{eq:basin-local} with $s=C'_H\log(2n)$, we have \eqref{eq:local-density-all-scales} for $r\le L_h/4$. As for $r>L_h/4$, cover $B(y,r)$ by $O((r/L_h)^d)$ cubes of radius $\lfloor L_h/8\rfloor$,
and we have
\begin{align*}
 |S_h^{\circ}(D)\cap B(y,r)|
 &\le C_H(\log(2n))^2\Big(\frac{r}{L_h}\Big)^d\big(L_h^4+h L_h^d\big)\\
 &= C_H(\log(2n))^2\big(r^d L_h^{4-d}+h r^d\big)
 \le C_H(\log(2n))^2\big(r^4+h r^d\big),
\end{align*}
where we use $L_h^{4-d}\le C L_h^{-2}\le C' h$ for $d>6$ in the last line. Combine them and take $C'_H$ large enough, we have \eqref{eq:local-density-all-scales}.

Next, fix $\nu>d+3$, $\xi>\nu+d(d-1)+3$, and $\delta>0$ such that
\[2d\delta<a,\quad \xi\delta<\frac{1}{2},\quad\delta<\frac{1}{d}.\]
Set $r_*:=(n/h)^{1/d}$. For each $y\in U_n'$, apply \eqref{eq:local-density-all-scales} with $r\le r_*$, and use the simple bound $|U_n'|\le n$ for $r>r_*$, we obtain
\begin{align}\label{eq:s3}
 \sum_{\substack{z\in U_n'\\ |y-z|\ge n^\delta}} k_2(y-z)
 &\le \sum_{\substack{\text{dyadic }r\\ n^\delta\le r\le r_*}} C_H(\log(2n))^2(r^4+h r^d) r^{2-d}
   + C n r_*^{2-d}\\
 &\le C_H(\log(2n))^2\big(n^{-\delta(d-6)} + h r_*^2\big),
\end{align}
where we remark that $h r_*^2 = h_0^{1-2/d} n^{\chi(a)}$, and $n^{-\delta(d-6)}\le 1$ for $n$ large enough.

For each $r_0\le r<n^\delta$, recall  the construction of cubes $Q_i$ of Lemma~\ref{lem:flagged-cubes}, and set
\[
 \ell_r:=\lceil(10(R+1)r)^d\rceil,\qquad h_r:=c_{\rm arm}^2\ell_r^{-2}.
\]
We say a cube $Q_i$ is \emph{flagged} if
\[
 \big|\{z\in D\cap B(ri,2r):A_z(h_r,\ell_r)\}\big| > C_1 r^{4+1/2}.
\]
Then \eqref{eq:test-count} with $L_{h_r}=\ell_r$, inner radius $2r$, and $s=r^{1/4}$ yields that for sufficiently large $C_1$,
\[
 \PP^D(Q_i\text{ is flagged})\le C r^d\exp(-c r^{1/4}).
\]
By choice of the parameters,
\[S_h^{\circ}(D)\cap B(ri,2r)\subseteq\{z\in D\cap B(ri,2r):A_z(h_r,\ell_r)\},\]
so for every unflagged $Q_i$ and every $y\in U_n'\cap Q_i$,
\[
 |U_n'\cap B(y,r)|\le C_1 r^{4+1/2}.
\]
This enables us to use Lemma~\ref{lem:flagged-cubes} and deduce that, with probability $1-O_H(n^{-H})$, $U_n'$ meets at most $n r^{-\nu}$ flagged cubes at every such radius.

Finally, on the annulus $r/2<|y-z|\le r$, cubes without a flag contribute at most $C n r^{6+\frac{1}{2}-d}$ to $\mathcal E_2(U_n')$, while each flagged cube contributes at most $C r^{2d} r^{2-d}$. Summing over $r$, we have
\[
 \sum_{\substack{y,z\in U_n'\\ |y-z|<n^\delta}} k_2(y-z)
 \le \sum_{\text{dyadic }r_0\le r<n^\delta}
 \big(C n r^{6+\frac{1}{2}-d}+C n r^{d+2-\nu}\big) + O(n)
 \le C n.
\]
Combine this with \eqref{eq:s3} proves the lemma.
\end{proof}

\subsection{The volume exponent}

\begin{proposition}\label{prop:exact-moment}
The number $2$ is a volume exponent; that is,
\begin{equation}\label{eq:mom}
 \sup_{\substack{D\subset\Z^d\text{ finite}\\ 0\in D}}
      \E^D[X_b(D)^j]\le C_j b^{-2j}
 \qquad(0<b\le h_0,\ j\ge1).
\end{equation}
\end{proposition}

\begin{proof}
Fix a volume exponent $t$ and $0<a<1/t$. On $\mathcal R_n$, let $U_n':=U_n\cap S_h^{\circ}(D)$ as in Lemma~\ref{lem:seg-energy}. When $U_n'\ne\varnothing$, define
\[
 W_n:=\Big\{y\in U_n':\sum_{z\in U_n'}k_2(y-z)\le \frac{2\mathcal E_2(U_n')}{|U_n'|}\Big\}.
\]
By Markov's inequality, $|W_n|\ge |U_n'|/2$. Applying \eqref{eq:count-cap} to $W_n$ gives
\[
 \capacity(U_n)\ge \capacity(W_n)\ge c\,\frac{|U_n'|^2}{\mathcal E_2(U_n')}.
\]
For $t<\frac{d-2}{2}$, we can choose $\frac{2}{d-2}<a<\frac{1}{t}$ so that $\chi(a)<0$. Then Lemma~\ref{lem:seg-energy} yields $|U_n'|\ge n/2$ and $\mathcal E_2(U_n')\le C n$ on $\mathcal R_n$ with probability $1-C_H n^{-H}$. By definition of capacity,  this implies $\capacity(U_n)\ge c n$. Lemma~\ref{lem:capacity-volume} with $A=1$ then shows that $2$ is a volume exponent.

For $d\ge8$, directly use $t_0=\frac{2d}{d-2}<\frac{d-2}{2}$. In the case $d=7$, iterate  Lemmas~\ref{lem:seg-energy} and~\ref{lem:capacity-volume} twice, as is shown in the table:
\[
\begin{array}{c|c|c|c|c}
 \text{initial }t & a & \chi(a) & \text{capacity exponent }A & \text{resulting }2/A \\ \hline
 14/5 & 1/3 & 1/21 & 9/10 & 20/9 \\
 20/9 & 5/12 & -1/84 & 1 & 2
\end{array}
\]
In the first row, the bound $\capacity(U_n)\ge c_H n^{20/21}/(\log(2n))^2$ exceeds $c'_H n^{9/10}$ for large $n$. In the second row, $\chi(a)<0$ yields linear energy, proving \eqref{eq:mom}.
\end{proof}

\begin{corollary}\label{cor:seg-energy}
For $\frac{2}{d-2}<a<\frac{1}{2}$, set $h:=h_0 n^{-a}$ and $U_n':=U_n\cap S_h^{\circ}(D)$ on $\mathcal R_n$. For every $H>0$,
\begin{equation}\label{eq:weak-linear-energy}
 \PP^D\Big(\mathcal R_n\cap\Big\{|U_n'|<\frac{n}{2}\ \text{ or }\ \mathcal E_2(U_n')>C n\Big\}\Big)
 \le C_H n^{-H},
\end{equation}
where $C$ is independent of $H$.
\end{corollary}

\begin{proof}
Apply Lemma~\ref{lem:seg-energy} with $t=2$ (from Proposition~\ref{prop:exact-moment}). Since $\chi(a)<0$, we have $(\log(2n))^2 n^{\chi(a)}\to0$ as $n\to\infty$, and the conclusion follows by choosing $C_H$ sufficiently large.
\end{proof}

\section{The radius before first contact}\label{sec:sharp-radius}

Recall $X_b(D)=|V_b(D)|$ from Definition~\ref{def:first-contact} and take $0<b_*\le h_0$. For $m\ge1$ and $q\in(0,1)$, define under $\mathbb P^D$ that
\begin{align}\label{eq:Nm}
 N_m(q):=\big|\{\text{interior edges with label}>q\text{ selected through the first }m\wedge\tau\text{ visits}\}\big|,
\end{align}
where we view the origin as first visit, and $\tau$ stands for the time that invasion stops when exiting $D$. Let
$\mathcal D_m(q,s)$ be the event that
\[
\text{the selected interior edges through the first }m\wedge \tau\text{ visits contain a }q\text{-open connected set of diameter}\ge s.
\]

Recall that in the setting of $\mathbb P^D$, we say an edge $e=uv$ is \emph{interior}, if $u,v\in D$.
If a  non-visited point $v$ is invaded through an edge $uv$, we call $u$ the \emph{parent} of $v$, and we call this move an \emph{arrival} at $v$.
Further, we abbreviate by $\Delta$ the degree of a vertex in our graph $G_d(R)$.

\begin{lemma}\label{lem:cluster-tests}
For every integer $m\ge1$, $0\le v\le p_c/2$, and $s\ge2$,
\begin{align}
 \E^D\big[1+N_m(p_c-v)\big]&\le C(\sqrt m+vm),\label{eq:count-heavy}\\
 \PP^D\big(\mathcal D_m(p_c-v,s)\big)&\le C(\sqrt m+vm)s^{-2}e^{-c s\sqrt v}. \label{eq:sharp-tests}
\end{align}
Moreover, for $q<p$ in a fixed compact subinterval of $(0,1)$,
\begin{equation}\label{eq:sharp-tilt}
 \PP^D\big(\mathcal D_m(p,s)\big)\le e^{Cm(p-q)^2}\PP^D\big(\mathcal D_m(q,s)\big)^{1/2}.
\end{equation}
\end{lemma}

\begin{proof}
Sum \eqref{eq:bins-final} over $D$ and apply \eqref{eq:mom}, we have
\begin{align}\label{eq:lad}
 \E^D\big|\{\text{interior edges selected in }(p_c+b,p_c+2b]\}\big|
 \ \le\ C\,b\,\E^D\big[X_b(D)\big]\ \le\ \frac{C}{b}.
\end{align}
Fix $0<u\le b_*$, sum up \eqref{eq:lad} with parameter $b=2^j u\le b_*$, $0\le j\le \log_2 (b_*/u)$, we have
\begin{align*}
 \sum_{\substack{j\ge0\\ 2^j u\le b_*}} C\,2^j u\,\E^D[X_{2^j u}(D)]
 \le \sum_{j\ge0}\frac{C}{2^j u}
 \le \frac{2C}{u}.
\end{align*}
Any arrival with label $>p_c+2^{\lfloor\log_2(b_*/u)\rfloor}b_*$ (i.e. with label higher than all $2^j u$ in the summation) has its parent in $V_{b_*/2}(D)$, so by \eqref{eq:mom} the expected count of such arrivals is $O(1)$.
Therefore, the expected number of interior arrivals above $p_c+u$ in the entire run is at most $C/u$.

During the first $m$ visits, at most $\Delta m$ interior edges have been investigated by the invasion, and their labels are i.i.d. $\mathtt{Unif}[0,1]$ when first explored. Thus the expected number of newly compared interior edges with label in $(p_c-v,p_c+u]$ is at most $\Delta m(v+u)$.
Combining this with the previous count on arrivals above $p_c+u$ yields
\[
 \E^D\big[1+N_m(p_c-v)\big]\le 1+\Delta m(v+u)+\frac{C}{u}\qquad(0<u\le b_*).
\]
Therefore, \eqref{eq:count-heavy}  follows by taking $u:=m^{-1/2}$ and choosing $C$ large enough.

Test $\clu_z(p_c-v;D)$ at each entrance $z$ in the sense of Definition~\ref{def:entrance_cluster}. At most $1+N_m(p_c-v)$ such tests are launched before visit $m$. Conditionally on the history before a test, having diameter at least $s$ requires an arm of radius at least $s/2$ from $z$, whose probability is at most $C s^{-2}e^{-c s\sqrt v}$ by \eqref{eq:arm}.
Sum over all tests and apply \eqref{eq:count-heavy}, we have
\[
 \PP^D\big(\mathcal D_m(p_c-v,s)\big)
 \le C\,\E^D\big[1+N_m(p_c-v)\big]\,s^{-2}e^{-c s\sqrt v}
 \le C(\sqrt m+vm)\,s^{-2}e^{-c s\sqrt v}.
\]

We alter $\mathbb P^D$ by changing the label density of all interior edges to
\[
 \iota_q(y):=\begin{cases}
  \dfrac{q}{p}, & y<p,\\[6pt]
  \dfrac{1-q}{1-p}, & y\ge p,
 \end{cases}
\]
and denote the new measure by  $\PP_{\rm tilt}$. Let
\[
 F_{\rm tilt}(y):=\int_0^y\iota_q(y)\mathrm{d}y
\]
be the corresponding distribution function.
Apply $F_{\rm tilt}$ to the model under $\mathbb P_{\rm tilt}$, denote the resulting law by $\PP_*$. The distribution of an interior label L will experience
\[
(L\text{ under }\mathbb P^D)\sim \mathtt{Unif}[0,1]\implies (L\text{ under }\mathbb P_{\rm tilt})\sim(\iota_q)\implies (L\text{ under }\mathbb P_{*})\sim\mathtt{Unif}[0,1],
\]
while all the exit labels (for edges connecting $D$ and $D^c$) are lowered under $\mathbb P_*$ (compared to $\mathbb P_{\rm tilt}$ or $\mathbb P^D$) because $F_{\rm tilt}(y)\le y$ for every $y\in[0,1]$.

Since $F_{\rm tilt}$ is strictly
increasing, $F_{\rm tilt}\circ\mathbb P_{\rm tilt}$ has the same invasion dynamic as $\mathbb P_{\rm tilt}$. Moreover, since $F_{\rm tilt}(p)=q$, an
interior edge that is $p$-open under $\PP_{\rm tilt}$ is $q$-open under $\PP_*$;
and since its weak-exit labels are smaller, the exit occurs no later.
Recalling the event $\mathcal D_m$, we then have
\[
 \PP_{\rm tilt}\big(\mathcal D_m(p,s)\big)\ \le\ \PP_*\big(\mathcal D_m(q,s)\big)\ \le\ \PP^D\big(\mathcal D_m(q,s)\big).
\]

For every fixed $m$, denote by $e_1,\dots,e_N$ the interior edges whose labels are inspected until
the $m$-th visit, denote by $(L_{e_i})$ their labels. In particular, $N\le\Delta m$.
Let
$\mathcal F_m$ be the $\sigma$-field generated by all labels inspected until the $m$-th visit. Define
\[
 \ell(\cdot):=\frac{\text{density of label of an interior edge}\text{ under }\PP^D}{\text{density of label of an interior edge}\text{ under }\PP_{\rm tilt}}
 =\frac{1}{\iota_q(\cdot)},
\quad
 L_m:=\prod_{i=1}^{N}\ell(L_{e_i}).
\]
Then
\[
L_m=\frac{\mathrm d \mathbb P^D}{\mathrm d\mathbb P_{\rm tilt}}|_{\mathcal F_m}.
\]
Since
\[
\mathbb E_{\rm tilt}[\ell(L_e)^2]=\int_0^1 \frac{1}{\iota_q(y)}\,dy
 = \frac{p^2}{q}+\frac{(1-p)^2}{1-q}
 = 1+\frac{(p-q)^2}{q(1-q)},
\]
we have
\[
 \E_{\rm tilt}[L_m^2]
= \E_{\rm tilt}[\mathbb E_{\rm tilt}\bracksof{L_m^2}{\mathcal F_{m-1}}]=\dots
\le\Big(1+\frac{(p-q)^2}{q(1-q)}\Big)^{N}
 \le\big(1+C(p-q)^2\big)^{\Delta m}\le e^{C\Delta m(p-q)^2}.
\]

Observe that $\mathcal D_m(p,s)\in\mathcal F_m$, by Cauchy-Schwartz,
\[
 \PP^D\big(\mathcal D_m(p,s)\big)
 = \E_{\rm tilt}\big[L_m\,\one_{\mathcal D_m(p,s)}\big]
 \le \E_{\rm tilt}[L_m^2]^{1/2}\,\PP_{\rm tilt}\big(\mathcal D_m(p,s)\big)^{1/2}
 \le e^{Cm(p-q)^2}\,\PP^D\big(\mathcal D_m(q,s)\big)^{1/2},
\]
which proves \eqref{eq:sharp-tilt}.
\end{proof}

\begin{proposition}\label{prop:seg-radius}
Define
\[
 \rho_b(D):=\max_{z\in V_b(D)}|z|.
\]
Recall $f_b^D$ from Section~\ref{sec:local-exploration}.
For every $H>0$, $0<b\le b_*$, and $r\ge0$,
\begin{align}
 \PP^D(\rho_b(D)\ge r)&\le C_H(1+r\sqrt b)^{-H},\label{eq:seg-radius}\\
 \sum_{|z|\ge r} f_b^D(z)&\le C_H b^{-2}(1+r\sqrt b)^{-H}. \label{eq:sharp-weight}
\end{align}
\end{proposition}

\begin{figure}[ht]
\centering
\begin{tikzpicture}[scale=0.9,>=stealth]
  \draw[thick,dashed] (0,0) circle (2.2);
  \draw[thick] (0,0) circle (0.85);
  \fill (0,0) circle (1.8pt) node[below left] {$0$};
  \node[font=\footnotesize] at (0.35,-0.55) {$B(0,r/4)$};
  \node[font=\footnotesize] at (1.85,-1.65) {$B(0,r)$};
  \fill[blue!70!black] (0.55,0.45) circle (2pt);
  \node[blue!70!black,font=\footnotesize,above left] at (0.65,0.5) {$z_h\in S_h(D)$};
  \fill[red!80!black] (2.45,0.65) circle (2pt);
  \node[red!80!black,font=\footnotesize,right] at (2.5,0.65) {$z\in V_b(D)$};
  \draw[thick,blue!70!black,decorate,decoration={random steps,segment length=4pt,amplitude=1.2pt}]
    (0.55,0.45) -- (1.5,0.75) -- (2.45,0.65);
  \node[blue!70!black,font=\footnotesize,above] at (1.55,0.85) {$(p_c+h)$-open, diam $\ge r/2$};
\end{tikzpicture}
\caption{Geometric event in the proof of Proposition~\ref{prop:seg-radius}: on $\{\rho_b(D)\ge r\}\cap\{\rho_h(D)<r/4\}\cap\{X_b(D)\le m\}$, first contact $z_h$ with $S_h(D)$ occurs within distance $r/4+R$ of the origin, and the subsequent $(p_c+h)$-open invasion segment reaches $z\in V_b(D)$ at distance $\ge r$, forcing $\mathcal D_m(p_c+h,r/2)$.}
\label{fig:radius-doubling}
\end{figure}
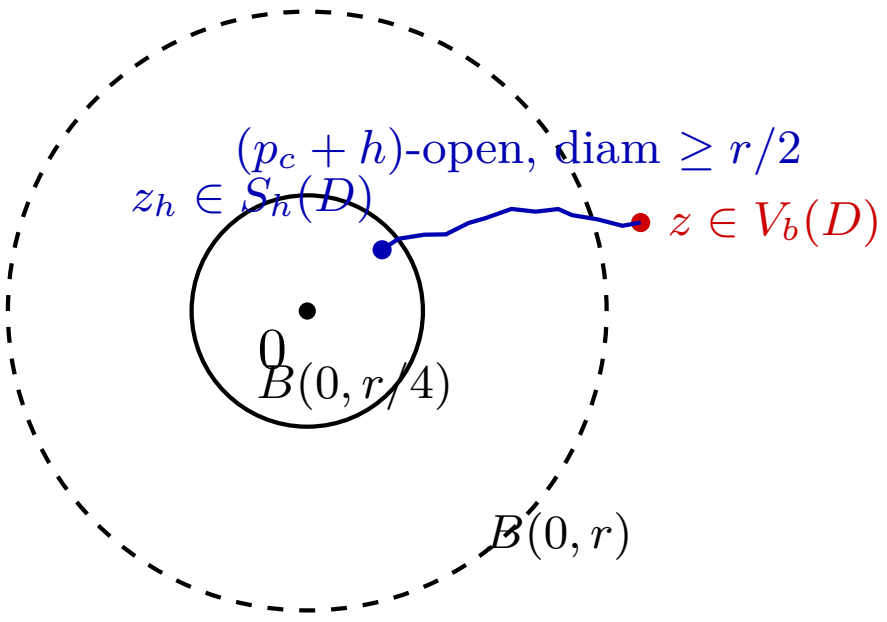

\begin{proof}
Let us begin with \eqref{eq:sharp-weight}.
Set $u:=r\sqrt b$. We can assume $u$ is large enough because if $u$ is bounded, \eqref{eq:sharp-weight} trivially holds. Set $h:=64b\le b_*$, $m:=\lceil b^{-2}\sqrt u\rceil$. On the event
\[
 \{\rho_b(D)\ge r\}\cap\{\rho_h(D)<r/4\}\cap\{X_b(D)\le m\},
\]
since $S_b(D)\subseteq S_h(D)$, the first contact $z_h$ with $S_h(D)$ happens within distance $r/4+R$ of the origin.
Every visit $z\in V_b(D)$ must happen later than $z_h$, because otherwise, we would have a contradiction at
$|z|\le\rho_h(D)<r/4$, see Figure~\ref{fig:radius-doubling}.

After $z_h$, all the edges invaded later must have label $<p_c+h$,
so $z$ is joined to $z_h$ by a $(p_c+h)$-open path of interior edges.
For $r\ge 4R$, this implies $\mathcal D_m(p_c+h,r/2)$, and thus
\begin{equation}\label{eq:radius-split}
 \PP^D(\rho_b(D)\ge r)
 \le \PP^D(\rho_h(D)\ge r/4) + \PP^D(X_b(D)>m) + \PP^D\big(\mathcal D_m(p_c+h,r/2)\big).
\end{equation}

Since we took $64b\le b_*\le b_{\max}$, \eqref{eq:bmax} gives $b\le b_{\max}/64<p_c/2$, so Lemma~\ref{lem:cluster-tests} applies with $v=b$.
Take  $s=r/2$ in \eqref{eq:sharp-tests}, the factor $(\sqrt m+bm)(r/2)^{-2}=O(1)$ for $u\ge1$, so \[\PP(\mathcal D_m(p_c-b,r/2))\le C e^{-cu}.\]

Applying \eqref{eq:sharp-tilt} with $p=p_c+h$ and $q=p_c-b$ gives $e^{Cm(65b)^2}\le e^{C'\sqrt u}$, so
\[
 \PP^D\big(\mathcal D_m(p_c+h,r/2)\big)
 \le e^{C'\sqrt u}\,(C e^{-cu})^{1/2}
 \le C_H u^{-H}.
\]
By \eqref{eq:mom} and Markov's inequality, $\PP^D(X_b(D)>m)\le C_H u^{-H}$. Inserting both bounds into \eqref{eq:radius-split}, we have
\begin{align}\label{eq:it}
 \PP^D(\rho_b(D)\ge r)\le \PP^D(\rho_{64b}(D)\ge r/4) + C_H u^{-H}.
\end{align}

Iterating \eqref{eq:it} $i$ times, we have
\[
 \PP^D(\rho_b(D)\ge r)\ \le\ \PP^D(\rho_{64^ib}(D)\ge r/4^i)
 +C_H\sum_{j=0}^{i-1}(2^ju)^{-H}.
\]
Choose $i$ so that $b':=64^i b\in(b_*/64,b_*]$. Since $\rho_{b'}(D)\le R X_{b'}(D)$, \eqref{eq:mom} gives
\[\PP(\rho_{b'}(D)\ge r/4^i)\le C_H(2^i u)^{-H}.\] Summing over $i$ proves \eqref{eq:seg-radius}.

Finally, by Cauchy--Schwarz,
\[
 \sum_{|z|\ge r} f_b^D(z)
 \le \E^D\big[X_b(D)\one_{\{\rho_b(D)\ge r\}}\big]
 \le \E^D[X_b(D)^2]^{1/2}\,\PP^D(\rho_b(D)\ge r)^{1/2},
\]
and \eqref{eq:sharp-weight} follows by
combining \eqref{eq:mom} and \eqref{eq:seg-radius} with exponent $2H$.
\end{proof}

\section{A specified interior site and a specified exit}\label{sec:sharp-exit}

Recall from Section~\ref{sec:local-exploration} that we denote
\[f_b^D(z)=\PP^D(z\in V_b(D)),\quad K_\ell(z)=k_2(z)\one_{B(0,3\ell)}(z).\]
Recall that $a_b^D(z)$ is the probability under $\PP^D$ of entering $z\in D$ along an interior edge with label $>p_c+b$, and that $M_D(z)$ is the largest label accepted strictly after discovering $z$ up to exit.
Write $b_j:=2^{-j}b_*$, define
\[
 F_D(z):=\sum_{j\ge1} b_j f_{b_j}^D(z),\qquad
 Y_D(z):=\min\{(M_D(z)-p_c)_+,b_*\}.
\]
Since $F_D(z)=\sum_{j\ge 1}b_j\PP^D((M_D(z)-p_c)_+>b_j)$, we have
\[
 \E^D[Y_D(z)]\le F_D(z)\le 2\,\E^D[Y_D(z)].
\]

Recall that under $\mathbb P^D$, if a vertex $v$ is invaded through the edge $uv$, then $u$ is \emph{parent} of $v$, and this action is the \emph{arrival} at $v$.

\begin{lemma}\label{lem:dyadic-density}
Uniformly in finite set $D$ containing the origin and $x\in\Z^d$,
\begin{equation}\label{eq:sharp-density}
 F_D(x)\le C k_2(x).
\end{equation}
\end{lemma}

\begin{proof}

Fix $z\in D$. For $N\ge1$, summing \eqref{eq:bins-final} over $b=b_j$, we have
\[
 a_{b_N}^D(z)-a_{b_*}^D(z)
 =\sum_{j=1}^N\big(a_{b_j}^D(z)-a_{b_{j-1}}^D(z)\big)
 \le C\sum_{j=1}^N b_j(\one_R*f_{b_j}^D)(z).
\]
Since $a_{b_N}^D(z)\uparrow a_0^D(z)$ as $N\to\infty$, by monotone convergence,
\begin{equation}\label{eq:dyadic-arrivals}
 a_{b_j}^D(z)\le a_0^D(z)\le a_{b_*}^D(z)+C(\one_R*F_D)(z).
\end{equation}
An arrival at $z$ with label $>p_c+b_*$ has a parent in $V_{b_*}(D)$ at distance at least $|z|-R$, so \eqref{eq:seg-radius} implies that
\[a_{b_*}^D(z)\le C_H(1+|z|)^{-H}\]
for every $H>0$. Splitting the convolution at $|z|=|x|/2$, we have
\[
 (k_2*a_{b_*}^D)(x)\le C k_2(x).
\]

Define \[A_D:=\sup_{x\in\Z^d} \frac{F_D(x)}{k_2(x)}.\] For $r:=|x|$ sufficiently large, choose $j_0$ such that $b_{j_0}\le r^{-2}<2b_{j_0}$, define
\[
 \ell_j:=\max\left\{2R+2,\ \left\lfloor\frac{\alpha b_j^{-1/2}}{1+|j-j_0|}\right\rfloor\right\}.
\]
By taking $b_*$ and $\alpha$ small enough, we can make sure that $\ell_j$ satisfies the hypothesis of \eqref{eq:face}. Moreover, it is not hard to check that
\begin{equation}\label{eq:truncated-kernel}
 K_\ell*\one_R*k_2\le C\ell^2 k_2.
\end{equation}

Combine \eqref{eq:face} with  \eqref{eq:dyadic-arrivals} and \eqref{eq:truncated-kernel}, we have
\[
 F_D(x)
 \le C k_2(x)
   + C A_D k_2(x)\sum_{j\ge1} b_j\ell_j^2
   + C\sum_{j\ge1} b_j(\varphi_{\ell_j}*f_{b_j}^D)(x),
\]
where
\[
 \sum_{j\ge1} b_j\ell_j^2
 \le C_R b_* + C\alpha^2\sum_{j\ge1}(1+|j-j_0|)^{-2}.
\]
By choosing $b_*$ and $\alpha$ sufficiently small,
\begin{equation}\label{eq:density-absorption}
 F_D(x)\le \Big(C+\frac{A_D}{2}\Big)k_2(x)
       + C\sum_{j\ge1} b_j(\varphi_{\ell_j}*f_{b_j}^D)(x).
\end{equation}

By \eqref{eq:mom}, $\sum_z f_{b_j}^D(z)\le C b_j^{-2}$. Since $\ell_j^{-d}\le C_\alpha b_j^{d/2}(1+|j-j_0|)^d$, we have
\[
 b_j(\varphi_{\ell_j}*f_{b_j}^D)(x)
 \le
 \begin{cases}
  C_\alpha\,b_{j_0}^{\frac{d}{2}-1}\,2^{-n(\frac{d}{2}-1)}(1+n)^d, & j=j_0+n,\\[4pt]
  C_{\alpha,H}\,b_{j_0}^{\frac{d}{2}-1}\,2^{-n(H-d+2)/2}(1+n)^d, & j=j_0-n.
 \end{cases}
\]
Take $H>d-2$, the sum in \eqref{eq:density-absorption} is at most $C b_{j_0}^{d/2-1}\le C' r^{2-d}$. Then take supreme over $x$, we have $A_D\le C+A_D/2$. This proves \eqref{eq:sharp-density}.
\end{proof}

We are now ready to assemble the ingredients for the main upper bound:
\begin{proof}[Proof of Proposition~\ref{prop:point}]

Combining \eqref{eq:dyadic-arrivals} and \eqref{eq:sharp-density}, and use the simple fact (since $\one_R*k_2\le C k_2$), we have
\[a_0^D(z)\le C k_2(z).\]
Then apply \eqref{eq:g} and \eqref{eq:kernel},
\[
 g_D(z)\le C\big[k_2*(\delta_0+a_0^D)\big](z)\le C' k_4(z).
\]
This proves \eqref{eq:occ}.

Fix $w\notin D$, $0<b\le b_*$, and $e=(u,w)$ with $u\in D$. Condition on $\{L_e>p_c+b\}$, by Lemma \ref{lem:cond-product},  $L_e\sim\mathtt{Unif}[p_c+b,1]$ independently of $\{u\in V_b(D)\}$. Since exiting via $e$ with label in the range $(p_c+b,p_c+2b]$ requires $u\in V_b(D)$, we have
\[
 \PP^D\big(\text{first exit is via }e,\ p_c+b<L_e\le p_c+2b\big)
 \le \frac{b}{1-p_c-b}\,f_b^D(u).
\]
If $L_e>p_c+b_*$, then $u\in V_{b_*}(D)$, and \eqref{eq:seg-radius} bounds the exit probability by $C_H(1+|w|)^{-H}$, which is negligible.

Sum over all the cases $\{L_e\in (p_c+b_j,p_c+b_{j-1}]\}$ and all the $\Delta$ neighbors of $w$, we have by union bounds and \eqref{eq:sharp-density} that
\[
 \PP^D(\text{first exit from }D\text{ is at }w)
 \le C\sum_{\substack{u\in D\\ u\sim w}}F_D(u) + C_H(1+|w|)^{-H}
 \le C' k_2(w).
\]
This proves \eqref{eq:exit}.
\end{proof}

\section{Two local invasions and a common critical cluster}\label{sec:sharp-lower}
In this section, we need to study the interaction of two clusters. Their seeds are assumed to be $0$ and $x$. Write $r:=|x|$.

\subsection{Stopping just after a critical cluster is exhausted}\label{sec:stopping}
\begin{definition}\label{def:success}
Fix an cube $B(0,\ell)$, and take $m\ge1$, $\lambda_P\ge2$.
Run ordinary invasion from the origin in $B(0,\ell)$, and kill it at first arriving $\partial_R B(0,\ell)$ (which means slightly stricter than $\mathbb P^{B(0,\ell)}$).
Counting the origin as visit $1$ and record the visiting sequence, denote
\[
M:=\min_j\setof{j\in[m,\lambda_Pm]}{\text{ after the $j$-th visit, all frontier edges have labels }>p_c}.
\]
We say the process fails if $M=\emptyset$ (which may happen if the process is killed at boundary, or there is no such $j$ in the interval).
Denote by $\mathcal S_{m,\ell}$ the event of success. Given $\mathcal S_{m,\ell}$, denote by $P$ the set of visited vertices, and denote by $\mathcal H_{m,\ell}$ the $\sigma$-field generated by the ordered winning edges, their labels, and the successful final test.
\end{definition}

Apply Lemma~\ref{lem:cond-product} with $A=P$ and $f(e)=s_e\vee p_c$, it is not hard to show that
\begin{lemma}\label{lem:completed-law}
Conditionally on $\mathcal S_{m,\ell}$ and $\mathcal H_{m,\ell}$, the labels on edges $e\in E(P,P^c)$ are independent with $L_e\sim\mathtt{Unif}[s_e\vee p_c,1]$, where $s_e$ is the threshold of Corollary~\ref{cor:unused-labels}. Edges with both endpoints in $P^c$ have i.i.d.\ $\mathtt{Unif}[0,1]$ labels, independent of the frontier labels.
\end{lemma}

\begin{lemma}\label{lem:completed-location}
There exist $\lambda_P\ge2$ and  $\varepsilon>0$, so that for $m:=\lfloor\varepsilon \ell^4\rfloor$ and all sufficiently large $\ell$,
\[\PP\big(\mathcal S_{m,\ell},\ P\subseteq B(0,\ell/2),\ m\le |P|\le \lambda_P m\big)\ge 3/4.\]
\end{lemma}
\begin{proof}
Compare Definition \eqref{def:success} to the weak-exit invasion $\mathbb P^D$ with $D:=B(0,4R(\lambda_Pm+m+1))$. Since edges in $G_d(R)$ has length at most $R$, we can couple the two processes so that they share the same first $\lambda_Pm+m$ vertices.

As in Definition~\ref{def:entrance_cluster}, test each new critical cluster upon entrance. Let
\[N_{\rm test}:=1+N_m(p_c)\]
be the number of clusters tested by visit $m$, were $N_m$ was defined in \eqref{eq:Nm}, and denote by $(\mathcal K_j)$ the tested cluster and let $(z_j)$ be their entrances.
By \eqref{eq:count-heavy} with $v=0$, $\E[N_{\rm test}]\le C\sqrt m$.
By Corollary~\ref{cor:unused-labels}, conditionally on the history before the $j$-th test,  $\mathcal K_j$ is stochastically dominated by an ordinary critical cluster.

For any $k\ge1$, $|\mathcal K_j|>k$ implies that,
$\mathcal K_j\not\subseteq\partial_R B(z_j,\lfloor k^{1/4}\rfloor)$, or it contains more than $k$ vertices inside the ball $B(z_j,\lfloor k^{1/4}\rfloor)$. So by \eqref{eq:arm}, \MF, and Markov's inequality,
\[
 \PP(|\mathcal K_j|>k\mid \text{history before test }j)
 \le C k^{-1/2} + \frac{C k^{1/2}}{k}
 \le 2C k^{-1/2}.
\]

Take $k=(\lambda_P-1)m$ and sum over $j\ge1$, we have
\[
 \PP\Big(\max_{1\le j\le N_{\rm test}}|\mathcal K_j|>(\lambda_P-1)m\Big)
 \le \sum_{j=1}^\infty \PP(N_{\rm test}\ge j)\cdot 2C k^{-1/2}
 = 2C k^{-1/2}\E[N_{\rm test}]
 \le \frac{C'}{\sqrt{\lambda_P-1}}
 \le \frac{1}{16}
\]
for $\lambda_P$ sufficiently large.
On the complement of this event, every cluster has at most $(\lambda_P-1)m$ vertices, so the cluster alive at time $m$ (the $m$-th visit) has been fully invaded by time  $\lambda_P m$.

Abbreviate $b':=A_{\rm loc}/\ell^2$, recall $X_b(D)$ from
Definition \ref{def:first-contact} and $\rho_b(D)$ from
Proposition~\ref{prop:seg-radius}.
On the event $\{X_{b'}(D)<\lambda_P m\}$, some entrance $z$ occurring by the time $\lambda_P m$ has their cluster $\clu_z(p_c+b';D)$ reaching $\partial_R D$. For large $\ell$ this implies an arm of radius $\lfloor c/\sqrt{b'}\rfloor$. Condition on the history before each test (there are at most $1+N_{\lambda_P m}(p_c)$ tests), apply \eqref{eq:near-arm} and \eqref{eq:count-heavy} at $v=0$, we have
\[
 \PP\big(X_{b'}(D)<\lambda_P m\big)
 \le C b'\,\E\big[1+N_{\lambda_P m}(p_c)\big]
 \le C' b'\sqrt{\lambda_P m}
 \le C' A_{\rm loc}\sqrt{\lambda_P\varepsilon}.
\]
Choose $A_{\rm loc}$ large enough and $\varepsilon$ small enough, by \eqref{eq:seg-radius} (with $b=b'$ and $r=\ell/2$), we have
\[\PP(\rho_{b'}(D)>\ell/2)\le 1/16,\quad C' A_{\rm loc}\sqrt{\lambda_P\varepsilon}\le 1/16.
\]
On $\{X_{b'}(D)\ge\lambda_P m\}\cap\{\rho_{b'}(D)\le\ell/2\}$, the first $\lambda_P m$ vertices lie in $B(0,\ell/2)$. These three error terms have probability at most $3/16<1/4$.
\end{proof}

\begin{lemma}\label{lem:completed-seg}
Recall $\lambda_P,\varepsilon,m$ from Lemma~\ref{lem:completed-location}. For $\eta\in(0,1/4)$, let $G$ be the set obtained by deleting from $P$ the first $\lfloor\eta m\rfloor$ visited vertices. There exist $C_E<\infty$, $c_{\rm hist}>0$ and $\beta_\eta<\infty$ such that, for all large enough $\ell$, with probability at least $\frac 5 8$ we have the following events:
\begin{enumerate}
\item $\mathcal S_{m,\ell}$ occurs with $P\subseteq B(0,\ell/2)$,
\item $m\le|P|\le\lambda_P m$,
\item $\mathcal E_2(G)\le C_E m$,
\item $s_e\le p_c+\beta_\eta/\sqrt m$ for every $e\in E(G,P^c)$.
\end{enumerate}
\end{lemma}
We remark that the constant $\frac58$ is not optimal, and we set
$c_{\rm hist}:=\frac58$; the statement holds with $\frac58$ and $c_{\rm hist}$ replaced by
any $p_0>0$.
\begin{proof}
Write $b:=\beta_\eta/\sqrt m$,  $D:=B(0,4R(\lambda_Pm+m+1))$,
$n:=(\lambda_P+1)m$, and set $h:=h_0n^{-a}$ with $\frac{2}{d-2}<a<\frac{1}{2}$.
Recall $U_n$ from Definition~\ref{def:retain} and $S_h^{\circ}(D)$ from
Definition~\ref{def:first-contact}.

{Below, we work on} the event

\begin{align*}
 \mathcal I:=\big\{&\mathcal S_{m,\ell},\ P\subseteq B(0,\ell/2),\ m\le |P|\le \lambda_P m,\ X_h(D)\vee X_b(D)<\lfloor\eta m\rfloor,\\
 &\mathcal E_2(U_n\cap S_h^{\circ}(D))\le Cn\big\}.
\end{align*}
Given this event, the first two items (in the list of four) are immediate.

By Corollary~\ref{cor:seg-energy} we have
$\PP(\mathcal E_2(U_n\cap S_h^{\circ}(D))>Cn)=o(1)$. Applying \eqref{eq:mom} and Markov's
inequality to $X_h(D)$ and to $X_b(D)$ separately gives
\begin{equation}\label{eq:xhb-bound}
 \PP\big(X_h(D)\ge\lfloor\eta m\rfloor\big)\le\frac{Ch^{-2}}{\lfloor\eta m\rfloor}=o(1),
 \qquad
 \PP\big(X_b(D)\ge\lfloor\eta m\rfloor\big)\le\frac{Cb^{-2}}{\lfloor\eta m\rfloor}
 =\frac{C'}{\eta\beta_\eta^2}\le\frac1{16},
\end{equation}
the last inequality for $\beta_\eta$ large enough; in particular
$\PP(X_h(D)\vee X_b(D)\ge\lfloor\eta m\rfloor)\le\frac1{16}+o(1)$.
On $\{X_h(D)<\lfloor\eta m\rfloor\}$, the first contact with $S_h(D)$ (Definition~\ref{def:first-contact}) occurs
before time $\lfloor\eta m\rfloor$, and then the invasion stays inside
$S_h^{\circ}(D)$ until it leaves $D$.
Since the first $n$ visits lie in $B(0,Rn)\subset D$, it leaves $D$ only after visit $n$.
Since $|P|=M\le\lambda_Pm\le n$, we have $P\subseteq U_n$. Since $G$ is the remaining vertices in $P$ after deleting the first $\lfloor\eta m\rfloor$ ones, we have
\[
 G\subseteq U_n\cap S_h^{\circ}(D),\ \mathcal E_2(G)\le Cn=C_Em,\qquad C_E:=C(\lambda_P+1),
\]
which is item 3.

For item 4 we use the second estimate of \eqref{eq:xhb-bound}. On
$\{X_b(D)<\lfloor\eta m\rfloor\}$, the
invasion has reached $D^c$ at level $p_c+b$ before visit $\lfloor\eta m\rfloor$,
so every edge it accepts afterwards has label $\le p_c+b$.
A frontier edge
$e\in E(G,P^c)$ has its endpoint in $G$ visited after time $\lfloor\eta m\rfloor$,
so it becomes a frontier edge only then. Therefore,
\[s_e\le p_c+b=p_c+\beta_\eta/\sqrt m,\]
which is item 4.

{
By Corollary~\ref{cor:seg-energy} and the fact that
$\mathbb P(X_h(D)\vee X_b(D)\ge\lfloor\eta m\rfloor)\le \frac 1 {16}+o(1)$,
\[
 \mathbb P(\mathcal I)\ge \frac34-\frac{1}{16}-o(1)\ \ge\ \frac58
\]
for all sufficiently large $\ell$.}
\end{proof}

\subsection{Critical clusters joining two sets through marked edges}
\label{sec:softbridge}

\begin{lemma}\label{lem:two-soft-sets}
Assume \MF{} in $d>6$,  fix $\lambda_*\ge1$ and $0<c_m\le C_m<\infty$. There exists $\eta_0>0$ such that for all $0<\eta\le\eta_0$, the following holds:

Let $r:=|o_1-o_2|$, $U_i\subset B(o_i,r/10)$, $c_m r^4\le m\le C_m r^4$, and $G_i\subset U_i$ ($i=1,2$) satisfy
\[
  m\le |U_i|\le \lambda_* m,\qquad |U_i\setminus G_i|\le\eta m,
  \qquad \mathcal E_2(G_i)\le \lambda_* m.
\]
In critical percolation on $W:=(U_1\cup U_2)^c$, for each cluster $\mathcal K$ let $N_i(\mathcal K):=|E(G_i,\mathcal K)|$. For $b:=r^{-2}$ and all sufficiently large $r$,
\begin{equation}\label{eq:two-soft-sets}
 \E\bigg[\sum_{\mathcal K} \big(1-(1-b)^{N_1(\mathcal K)}\big)\big(1-(1-b)^{N_2(\mathcal K)}\big)\bigg]
 \ge c b^2 m^2 r^{2-d}.
\end{equation}
The same holds with $b$ replaced by $\lambda b$, for any fixed $\lambda>0$.
\end{lemma}

\begin{proof}
For $i=1,2$, define
\[
 G_i^+:=\Big\{u\in G_i:\sum_{v\in G_i} k_2(u-v)\le 4\lambda_*\Big\}.
\]
By Markov's inequality, since $\mathcal E_2(G_i)\le\lambda_* m$ and $|G_i|\ge(1-\eta)m$, we have $|G_i^+|\ge m/2$ for $\eta\le 1/4$. Comparing any $w\in\Z^d$ to its closest point in $G_i^+$, we have \[
\sum_{v\in G_i^+}k_2(w-v)\le 2^{d-2}\cdot 4\lambda_*.\]
Write $\mu_i:=(2^{d-2}\cdot 4\lambda_*)^{-1}\one_{G_i^+}$, then it is supported on $G_i$ with
\[\mu_i(G_i)\ge c_{\lambda_*} m,\quad k_2*\mu_i\le 1.\]

Set $A:=(U_1\setminus G_1)\cup(U_2\setminus G_2)$. On the full lattice, \MF{} implies that
\[
 \sum_{u,v}\mu_1(u)\mu_2(v)\,\tau_{p_c}(u-v)\ge c_{\lambda_*} m^2 r^{2-d}.
\]
By BK, pairs joined by a simple open path visiting $A$ contribute at most
\[
 \sum_{a\in A}(\tau_{p_c}*\mu_1)(a)(\tau_{p_c}*\mu_2)(a)
 \le C\lambda_*\eta m^2 r^{2-d},
\]
since for $a\in U_i$ ($i=1,2$) we have $(\tau_{p_c}*\mu_i)(a)\le C$ and $(\tau_{p_c}*\mu_{3-i})(a)\le C\lambda_* m r^{2-d}$.
Choose $\eta$ sufficiently small, the weighted sum of connection probabilities in $G_d(R)[A^c]$ is at least $c'_{\lambda_*} m^2 r^{2-d}$.

On any simple open path in $A^c$ from $u\in G_1$ to $v\in G_2$, denote its last exit edge  from $U_1$ by $az$ ($a\in G_1$, $z\in W$), and then its first entrance edge  into $U_2$ by $wa'$ ($w\in W$, $a'\in G_2$). Applying BK to the path segments and summing over $\mu_1,\mu_2$, we have
\begin{equation}\label{eq:two-port-mass}
 \E\bigg[\sum_{\mathcal K} N_1(\mathcal K)N_2(\mathcal K)\bigg]\ge c_{\lambda_*} m^2 r^{2-d}.
\end{equation}

Define $h_i:=k_2*\one_{G_i}$. By BK,
\[
 \E\bigg[\sum_{\mathcal K} N_1(\mathcal K)^2 N_2(\mathcal K)\bigg]
 \le C\sum_{z\in\Z^d} h_1(z)^2 h_2(z).
\]
Splitting pairs in $G_1$ at distance $s:=m^{1/(d-2)}$ gives
\[
 \sum_{z\in\Z^d} h_1(z)^2
 \le C\mathcal E_4(G_1)
 \le C s^2\mathcal E_2(G_1) + C |G_1|^2 s^{4-d}
 \le C_{\lambda_*} m^{1+2/(d-2)}.
\]
Outside $B(o_2,r/3)$ we have $h_2\le C\lambda_* m r^{2-d}$, while inside $B(o_2,r/3)$ we have $h_1\le C\lambda_* m r^{2-d}$ and $\sum_{z\in B(o_2,r/3)}h_2(z)\le C\lambda_* m r^2$. Therefore,
\begin{align}\label{eq:rinf}
 \E\bigg[\sum_{\mathcal K} N_1(\mathcal K)^2 N_2(\mathcal K)\bigg]
 \le C_{\lambda_*} m^2 r^{2-d}\big(m^{2/(d-2)}+m r^{4-d}\big),
\end{align}
and similarly for $\E[\sum_{\mathcal K} N_1(\mathcal K)N_2(\mathcal K)^2]$.

Since $m\asymp r^4$ and $d>6$, \eqref{eq:rinf} is $o(1)$ as $r\rightarrow\infty$.

For $N_1\vee N_2\le r^2$, we have $1-(1-b)^{N_i}\ge (1-e^{-1})b N_i$. Using $N_1 N_2\one_{\{N_1\vee N_2>r^2\}}\le r^{-2}(N_1^2 N_2+N_1 N_2^2)$ together with \eqref{eq:two-port-mass} and \eqref{eq:rinf},
\[
 \E\bigg[\sum_{\mathcal K}\big(1-(1-b)^{N_1}\big)\big(1-(1-b)^{N_2}\big)\bigg]
 \ge c b^2\bigg(\E\bigg[\sum_{\mathcal K}N_1 N_2\bigg]
   - r^{-2}\E\bigg[\sum_{\mathcal K}(N_1^2 N_2+N_1 N_2^2)\bigg]\bigg)
 \ge c' b^2 m^2 r^{2-d}
\]
for all sufficiently large $r$. This  proves \eqref{eq:two-soft-sets}.
\end{proof}

\begin{lemma}\label{lem:one-soft-set}
Assume \MF{} in $d>6$, fix $\lambda_*\ge1$ and let $0<c_m\le C_m<\infty$. There exists $\eta_0>0$ such that for all $0<\eta\le\eta_0$ the following holds:

Let $r:=|x|$, $U\subseteq B(0,r/10)$, $G\subseteq U$, and $c_m r^4\le m\le C_m r^4$ satisfy
\[
 m\le |U|\le \lambda_* m,\qquad |U\setminus G|\le\eta m,\qquad
 \mathcal E_2(G)\le \lambda_* m.
\]
In critical percolation on $W:=U^c$, let $\mathcal K:=\clu_x(p_c;W)$ and $N:=|E(G,\mathcal K)|$. For $b:=r^{-2}$ and all sufficiently large $r$,
\begin{equation}\label{eq:one-soft-port}
 \E\big[1-(1-b)^N\big]\ge c b m r^{2-d}.
\end{equation}
The same holds with $b$ replaced by $\lambda b$, for any fixed $\lambda>0$.
\end{lemma}

\begin{proof}
Construct $\mu$ on $G$ with $\mu(G)\ge c_{\lambda_*} m$ and $k_2*\mu\le 1$ as in Lemma~\ref{lem:two-soft-sets}, set $A:=U\setminus G$. By \MF{} and BK,
\[
 \sum_u \mu(u)\tau_{p_c}(x-u)\ge c_{\lambda_*} m r^{2-d},\qquad
 \sum_{a\in A}(\tau_{p_c}*\mu)(a)\tau_{p_c}(x-a)\le C_{\lambda_*}\eta m r^{2-d}.
\]
Taking $\eta$ small enough, and splitting paths in $A^c$ at their last exit from $U$, then $\E[N]\ge c'_{\lambda_*} m r^{2-d}$.

For $h:=k_2*\one_G$, by BK we have
\[
 \E[N^2]
 \le C\sum_{z\in\Z^d} h(z)^2 k_2(z-x)
 \le C_{\lambda_*} m r^{2-d}\big(m^{2/(d-2)}+m r^{4-d}\big),
\]
where we split at $B(x,r/3)$ as in Lemma~\ref{lem:two-soft-sets}. Since $r^{-2}(m^{2/(d-2)}+m r^{4-d})=o(1)$ for $d>6$,
\[
 \E\big[1-(1-b)^N\big]
 \ge c b\big(\E[N] - r^{-2}\E[N^2]\big)
 \ge c' b m r^{2-d}
\]
for all sufficiently large $r$.
\end{proof}

\subsection{Entering the same exterior cluster}

\begin{definition}\label{def:capture}
Fix $\delta_{\rm bd},A_q>0$, $m,\ell\ge1$, and take disjoint cubes $Q_1,Q_2$ of radius $\ell$. We call the following conditions the \emph{capture setting}:
\begin{enumerate}
\item[(S1)]
For $i=1,2$, let $\mathcal H^{(i)}_{m,\ell}$ be the record of the process in Definition \ref{def:success} with parameters $m,\ell$ running in $Q_i$. Let $P_i$ be their visited sets. Assume
\[P_i\subseteq Q_i,\quad \operatorname{dist}(P_i,Q_i^c)\ge\delta_{\rm bd}\ell.\]

\item[(S2)] Conditionally on the records $\mathcal H^{(i)}_{m,\ell}$, we have independent label laws
\[
L_e\sim\mathtt{Unif}[s_e\vee p_c,1]\text{ for every }e\in E(P_1\cup P_2,(P_1\cup P_2)^c),\]
where $s_e$ is the threshold carried by the records, and \[L_e\sim\mathtt{Unif}[0,1]\text{ for edges with both endpoints in }(P_1\cup P_2)^c.\]
The two records $\mathcal H^{(i)}_{m,\ell}$ are functions of disjoint edge sets, and
since $\operatorname{dist}(P_i,Q_i^c)\ge\delta_{\rm bd}\ell$, the edges in
$E(P_1\cup P_2,(P_1\cup P_2)^c)$ are exactly the frontier edges of the two cubes
inspected by the two runs, so Lemma~\ref{lem:completed-law} applies to each run
separately.

\item[(S3)] Fix $v\in(P_1\cup P_2)^c$ and a finite set $\mathcal K\subseteq(P_1\cup P_2)^c$. Condition  on \[\{\clu_v(p_c;(P_1\cup P_2)^c)=\mathcal K\}.\]
This event is determined by the labels of the edges incident to $\mathcal K$, so all
other labels keep the laws in (S2); in particular, the labels on edges with both
endpoints outside $P_1\cup P_2\cup\mathcal K$ are i.i.d.\ $\mathtt{Unif}[0,1]$.
\item[(S4)] Suppose $q$ satisfies $p_c<q\le p_c+A_q\ell^{-2}$.
\end{enumerate}
We say invasion $i$ \emph{captures} $\mathcal K$ if it visits $\mathcal K$ strictly before its first visit to $\partial_R Q_i$ (the run stops at that visit, so no capture takes place at the rim itself).
\end{definition}
\begin{lemma}\label{lem:competing}
In the capture setting, there exist $\ell_0,C>0$ depending only on $A_q,\delta_{\rm bd},d,R$ such that for all $\ell\ge\ell_0$, conditionally on the existence of a $q$-open frontier edge from each $P_i$ into $\mathcal K$ (or on a designated such edge for each $i$),
\begin{equation}\label{eq:capture}
 \PP\big(\text{both invasions capture }\mathcal K\big)
 \ge \exp\!\big[-C\ell^{-4}(|P_1|+|P_2|)\big].
\end{equation}
The same bound holds with one cube and one record ($P_2=\varnothing$).
\end{lemma}

\begin{proof}
\step{Step 1}
Set $W':=(P_1\cup P_2\cup\mathcal K)^c$, and for $i=1,2$ define
\[
 S_i:=\big\{w\in W'\cap Q_i:w\leftrightarrow\partial_R Q_i\text{ in }W'\cap Q_i\text{ at level }q\big\}.
\]
The sets $S_1,S_2$ depend only on edges with both endpoints in $W'$, which retain their i.i.d.\ $\mathtt{Unif}[0,1]$ law under the conditioning on $\mathcal K$ and on edges from $P_1\cup P_2$ into $\mathcal K$.

\step{Step 2}
For any neighbor $y$ of $P_i$, the event $\{y\in S_i\}$ implies a $q$-open arm from $y$ to distance $m_\ell:=\lfloor c\ell/\sqrt{1+A_q}\rfloor$ (for $c>0$ small enough in terms of $\delta_{\rm bd}$ and $c_{\rm arm}$). By \eqref{eq:near-arm},
\begin{equation}\label{eq:capture-arm}
 \PP(y\in S_i)\le \pi_q(m_\ell)\le C_{A_q,\delta_{\rm bd}}\ell^{-2}.
\end{equation}

\step{Step 3}
Define $N:=\sum_{i=1}^2 |E(P_i,S_i)|$. By \eqref{eq:capture-arm} and bounded degree $\Delta$,
\[
 \E[N]\le C_{A_q,\delta_{\rm bd}}\ell^{-2}(|P_1|+|P_2|).
\]
Given $S_1,S_2$, the $N$ edges in $E(P_1,S_1)\cup E(P_2,S_2)$ are independent of the edges into $\mathcal K$, and each is $q$-open with probability
\[
 \frac{q-(s_e\vee p_c)}{1-(s_e\vee p_c)}\le \frac{q-p_c}{1-p_c}\le \theta_\ell:=\frac{A_q}{(1-p_c)\ell^2}.
\]
For $\ell$ large, $\theta_\ell\le 1/2$. By conditional independence and Jensen's inequality,
\begin{equation}\label{eq:capture-closed}
\begin{aligned}
 &\PP\big(\text{all }N\text{ edges are }q\text{-closed}\big)\\
 \ge &\E\big[(1-\theta_\ell)^N\big]
 \ge (1-\theta_\ell)^{\E[N]}
 \ge e^{-2\theta_\ell\E[N]}
 \ge \exp\!\big[-C_{A_q,\delta_{\rm bd}}\ell^{-4}(|P_1|+|P_2|)\big].
\end{aligned}
\end{equation}

\step{Step 4}
On the event that all $N$ edges are $q$-closed, no $q$-open path in $Q_i\setminus\mathcal K$ joins $P_i$ to $\partial_R Q_i$. While a $q$-open frontier edge into $\mathcal K$ remains available, invasion $i$ selects only edges of label $\le q$, so it cannot reach $\partial_R Q_i$ before visiting $\mathcal K$. Combining this with \eqref{eq:capture-closed} proves \eqref{eq:capture}. Setting $P_2:=\varnothing$ gives the single-cube case.
\end{proof}

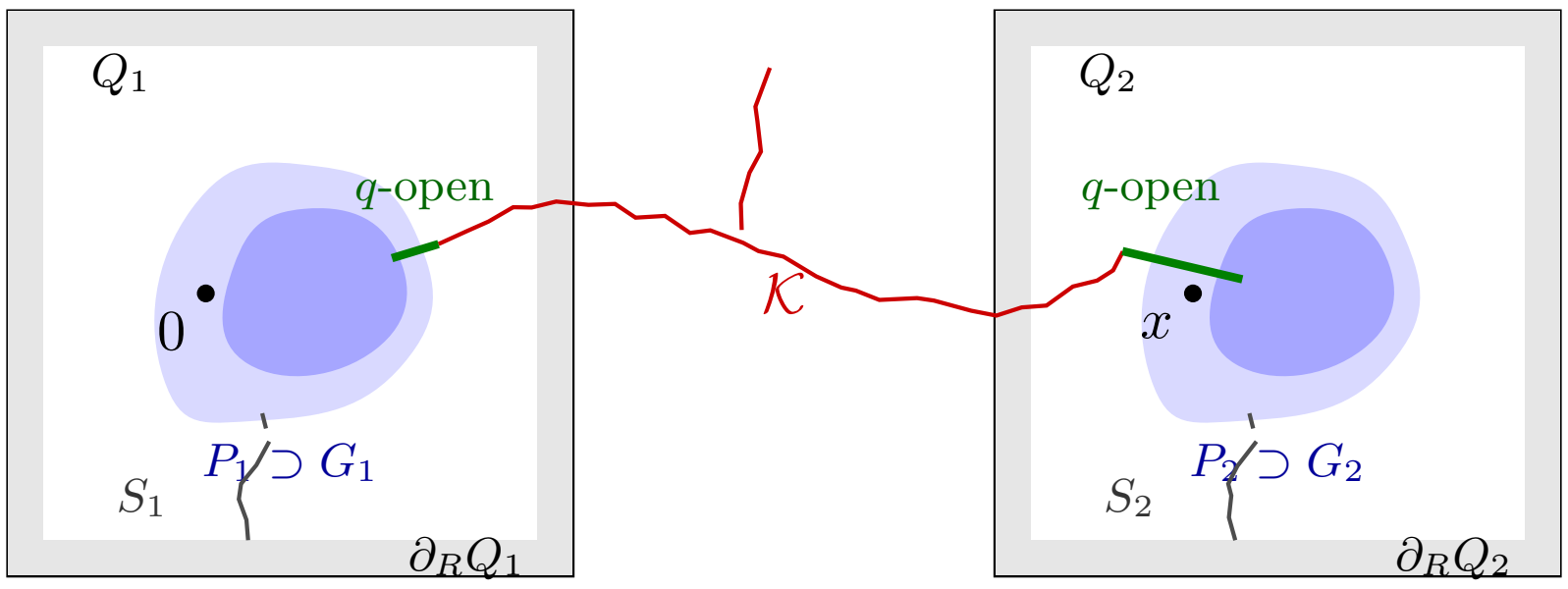
\begin{figure}[ht]
\centering
\begin{tikzpicture}[scale=0.95,>=stealth]
  \foreach \cx/\i in {0/1,7/2} {
    \begin{scope}[xshift=\cx cm]
      \draw[thick] (-2,-2) rectangle (2,2);
      \fill[gray!20] (-2,-2) rectangle (2,2);
      \fill[white] (-1.75,-1.75) rectangle (1.75,1.75);
      \fill[blue!15] plot[smooth cycle,tension=0.9] coordinates {(-0.9,-0.6) (-0.2,-0.9) (0.8,-0.5) (0.9,0.4) (0.2,0.9) (-0.7,0.6)};
      \fill[blue!35] plot[smooth cycle,tension=0.9] coordinates {(-0.3,-0.5) (0.6,-0.4) (0.75,0.3) (0.1,0.6) (-0.4,0.2)};
      \fill (-0.6,0) circle (1.8pt);
      \node[blue!60!black,font=\footnotesize] at (0,-1.2) {$P_\i\supset G_\i$};
      \node[font=\footnotesize] at (-1.2,1.55) {$Q_\i$};
      \node[font=\footnotesize] at (1.25,-1.88) {$\partial_R Q_\i$};
      \draw[thick,gray!60!black,decorate,decoration={random steps,segment length=4pt,amplitude=1pt}]
         (-0.3,-1.75) -- (-0.35,-1.35) -- (-0.15,-1.05);
      \draw[thick,dashed,gray!60!black] (-0.2,-0.85) -- (-0.15,-1.05);
      \node[font=\footnotesize,gray!40!black] at (-1.05,-1.45) {$S_\i$};
    \end{scope}
  }
  \node[below left] at (-0.6,0) {$0$};
  \node[below left] at (6.4,0) {$x$};
  \draw[thick,red!80!black,decorate,decoration={random steps,segment length=5pt,amplitude=1.5pt}]
     (1.05,0.35) .. controls (2.5,1.4) and (4.5,-1.0) .. (5.9,0.3);
  \draw[thick,red!80!black,decorate,decoration={random steps,segment length=5pt,amplitude=1.5pt}]
     (3.2,0.45) -- (3.4,1.6);
  \node[red!80!black] at (3.5,0.0) {$\mathcal K$};
  \draw[ultra thick,green!50!black] (0.72,0.25) -- (1.05,0.35);
  \draw[ultra thick,green!50!black] (5.9,0.3) -- (6.75,0.1);
  \node[green!40!black,font=\footnotesize,above] at (0.95,0.45) {$q$-open};
  \node[green!40!black,font=\footnotesize,above] at (6.1,0.45) {$q$-open};
\end{tikzpicture}
\caption{The lower bound construction. Each local invasion stops at $P_i\supset G_i$; an exterior critical cluster $\mathcal K$ meets both $G_1$ and $G_2$ via $q$-open edges. Closing all edges from $P_i$ to $S_i$ (dashed) forces capture of $\mathcal K$ before hitting $\partial_R Q_i$ (Lemma~\ref{lem:competing}).}
\label{fig:lower-bound}
\end{figure}

In the remaining two propositions, $\lambda_P,\varepsilon$ are the
constants of Lemma~\ref{lem:completed-location} and $\beta_\eta,C_E$ those of
Lemma~\ref{lem:completed-seg}. Take $\lambda_*>\lambda_P\vee C_E$, and choose
$\eta>0$ small enough for Lemmas~\ref{lem:two-soft-sets} and~\ref{lem:one-soft-set}.

\begin{proposition}\label{prop:forest-lower}
Assume \MF{} in $d>6$. Then there exists $c>0$ such that
\[
 \tau_F(x)\ge c(1+|x|)^{6-d}\qquad(x\in\Z^d).
\]
\end{proposition}

\begin{proof}
Let $r:=|x|$, $\ell:=\lfloor r/8\rfloor$ and
$m:=\lfloor\varepsilon\ell^4\rfloor$, so that $c_mr^4\le m\le C_mr^4$ for all
large $r$, and put
\[
 b:=r^{-2},\qquad \beta':=\frac{\beta_\eta}{\sqrt{c_m}},\qquad q:=p_c+(\beta'+1)b.
\]
for $r=|x|$ bounded, existence of a fixed path from $0$ to $x$ with labels $<p_c$ gives a positive lower bound. Denote $(o_1,o_2):=(0,x)$, and $Q_i:=B(o_i,\ell)$.
Assume $r$ is large so that $Q_i$ are disjoint.

\step{Step 1}
In each $Q_i$, run the stopping procedure of Definition \ref{def:success} translated by $o_i$, and write $\mathcal S^{(i)}_{m,\ell}$ and $\mathcal H^{(i)}_{m,\ell}$ for its success event and its record.
Since the two procedures have disjoint edge sets, Lemma~\ref{lem:completed-seg} ensures that $\mathcal S^{(1)}_{m,\ell}\cap\mathcal S^{(2)}_{m,\ell}$ occurs with the size, energy, and threshold bounds simultaneously with probability at least $c_{\rm hist}^2$. Condition on $\mathcal H^{(1)}_{m,\ell},\mathcal H^{(2)}_{m,\ell}$, and write $P_i,G_i$ for the visited sets and late parts, we see that
\[P_i\subset B(o_i,\ell/2)\subset B(o_i,r/10).\]

\step{Step 2}
By Lemmas~\ref{lem:completed-law} and~\ref{lem:completed-seg}, each edge $e\in E(G_i,P_i^c)$ has $s_e\le p_c+\beta' b$, so it has label $<q$ with probability \[\frac{q-(s_e\vee p_c)}{1-(s_e\vee p_c)}\ge b,\]
independent of other edges.
Conditionally on a finite critical cluster $\mathcal K$ in $(P_1\cup P_2)^c$, the probability that both $G_1$ and $G_2$ have a $q$-open edge into $\mathcal K$ is at least
\[
 \big(1-(1-b)^{N_1(\mathcal K)}\big)\big(1-(1-b)^{N_2(\mathcal K)}\big).
\]
Applying Lemma~\ref{lem:competing} with $\delta_{\rm bd}:=1/2$ and
$A_q:=(\beta'+1)/64$, and conditioning on the event that both edges exist, we obtain
\[
\mathbb P(\text{both invasions capture $\mathcal K$})\ge c>0.
\]

\step{Step 3}
Each event $\{\text{both invasions capture }\mathcal K\}$ implies
$\{0\leftrightarrow x\text{ in }F\}$: both invasions are subgraphs of $F$ and both visit
$\mathcal K$, so $0$ and $x$ lie in the same tree of $F$. The events are moreover disjoint
in $\mathcal K$, which is what allows Step~4 to replace a sum of probabilities by the
probability of a union. The point is that a single invasion cannot enter two critical
clusters of the relevant kind before it reaches the rim.

\smallskip\noindent\textbf{Claim.} Let $Q$ be a cube and let $P\subseteq Q$ be a set of
visited vertices all of whose frontier edges have label $>p_c$. Let $\mathcal K\ne
\mathcal K'$ be critical clusters disjoint from $P$, each containing a vertex outside $Q$.
Then the invasion from $P$ does not enter both $\mathcal K$ and $\mathcal K'$ before its
first visit to $\partial_RQ$.

\smallskip\noindent\emph{Proof.} Let $\mathcal K^{(1)},\mathcal K^{(2)}$ be the two clusters,
entered for the first time at times $n\le m$, and suppose that both times precede the first
visit to $\partial_RQ$. An edge of label $<p_c$ keeps the invasion inside the critical
cluster of its visited endpoint, so a cluster is left only through an edge of label $>p_c$;
in particular the edge $e$ selected at time $m$ satisfies $L_e>p_c$ (the labels are almost
surely distinct, so $L_e=p_c$ does not occur). If $n=m$, the vertex added at time $m$
belongs to $\mathcal K^{(1)}\cap\mathcal K^{(2)}$, and since critical clusters are maximal
$p_c$-connected sets this forces $\mathcal K^{(1)}=\mathcal K^{(2)}$. Hence $n<m$. Let $z$
be the vertex added at time $n$, so $z\in\mathcal K^{(1)}$, and let $y\in\mathcal K^{(1)}$
with $y\notin Q$. The invasion is connected and starts in $P\subseteq Q$, so it would have
to visit a vertex of $\partial_RQ$ before it could visit any vertex outside $Q$; as no
vertex of $\partial_RQ$ has been visited by time $m$, the vertex $y$ is not visited at that
time. Along the $p_c$-open path from $z$ to $y$ inside $\mathcal K^{(1)}$ there is therefore
an edge $e'$ joining a visited vertex to an unvisited one, and $L_{e'}<p_c$; thus $e'$ is a
frontier edge at time $m$ with $L_{e'}<p_c$. But $e$ is the frontier edge of minimal label
at that time, so $L_e\le L_{e'}<p_c$, a contradiction. $\square$

\smallskip\noindent Now let $\mathcal K\ne\mathcal K'$ both be adjacent to $G_1$ and to
$G_2$, and suppose that both invasions capture both of them. Apply the claim to invasion
$i$, with $Q=Q_i$ and $P=P_i$: its hypotheses hold, because $P_i\subseteq Q_i$, because
every frontier edge of $P_i$ has label $>p_c$ by Definition~\ref{def:success}, and because
$\mathcal K$ and $\mathcal K'$ each contain a vertex outside $Q_i$ --- indeed each of them
is adjacent to $G_{3-i}\subseteq P_{3-i}$, and a vertex $v\in Q_i$ adjacent to some
$u\in P_{3-i}$ would put $u$ in $\partial_RQ_{3-i}$, whereas $Q_1\cap Q_2=\varnothing$ and
$\operatorname{dist}(P_{3-i},Q_{3-i}^c)\ge\delta_{\rm bd}\ell>R$. The claim then gives
$\mathcal K=\mathcal K'$, so the events indexed by distinct clusters are disjoint, as
required.

\step{Step 4}
Sum over all finite $\mathcal K\subset(P_1\cup P_2)^c$  and apply Steps~2--3 and Lemma~\ref{lem:two-soft-sets}, we have
\begin{align*}
 \PP\big(0\leftrightarrow x\text{ in }F\mid\mathcal H^{(1)}_{m,\ell},\mathcal H^{(2)}_{m,\ell}\big)
 &\ \ge\ c\,\E\bigg[\sum_{\mathcal K}\big(1-(1-b)^{N_1(\mathcal K)}\big)\big(1-(1-b)^{N_2(\mathcal K)}\big)\\
 &\qquad\qquad\Big|\,\mathcal H^{(1)}_{m,\ell},\mathcal H^{(2)}_{m,\ell}\bigg]\\
 &\ \ge\ c' b^2 m^2 r^{2-d}\ \ge\ c'' r^{6-d}.
\end{align*}
Averaging over $\mathcal S^{(1)}_{m,\ell}\cap\mathcal S^{(2)}_{m,\ell}$ proves the proposition.
\end{proof}

\begin{proposition}\label{prop:invasion-lower}
Assume \MF{} in $d>6$. Then there exists $c>0$ such that
\[
 g(x)\ge c(1+|x|)^{4-d}\qquad(x\in\Z^d).
\]
\end{proposition}

\begin{proof}
{With $r:=|x|$ and the constants $\ell,m,b,\beta',q$ introduced in the proof of
Proposition~\ref{prop:forest-lower}, consider the process introduced by Definition~\ref{def:success} inside $B(0,\ell)$. Work on the
event of Lemma~\ref{lem:completed-seg}. It has probability
$\ge c_{\rm hist}$ and gives
\[P\subseteq B(0,\ell/2)\subset B(0,r/10),\,m\le|P|\le\lambda_Pm,\ \mathcal E_2(G)\le C_Em,\ s_e\le p_c+\beta_\eta/\sqrt m\]
for every edge $e\in E(G,P^c)$. Since
$m\ge c_mr^4$, the last bound is at most $p_c+\beta_\eta b/\sqrt{c_m}=p_c+\beta'b$.
Set}
\[
 \mathcal K:=\clu_x(p_c;P^c),\qquad N:=|E(G,\mathcal K)|.
\]
{By Lemma~\ref{lem:completed-law}, each edge of $E(G,\mathcal K)$ has label $\mathtt{Unif}[s_e\vee p_c,1]$ independently. So they are $q$-open with probability}
\[
 \frac{q-(s_e\vee p_c)}{1-(s_e\vee p_c)}\ \ge\ b .
\]
Conditionally on $\mathcal K$ and on the existence of a $q$-open edge in
$E(G,\mathcal K)$, the single-cube case of Lemma~\ref{lem:competing} gives a
uniform positive probability that the invasion captures $\mathcal K$, after which
it covers $\mathcal K$ and visits $x$. By Lemma~\ref{lem:one-soft-set} with $U=P$, we have
\[
 \PP(x\in I(0)\mid\mathcal H_{m,\ell})
 \ge c\,\E\big[1-(1-b)^N\mid\mathcal H_{m,\ell}\big]
 \ge c' b m r^{2-d}
 \ge c'' r^{4-d}.
\]
Averaging over the event of Lemma~\ref{lem:completed-seg} yields
$g(x)\ge c''' r^{4-d}$.
\end{proof}

\section{Proof of the main theorems}\label{sec:proofs}

\begin{proof}[Proof of Theorem~\ref{thm:criterion}]
Under \MF, Proposition~\ref{prop:upper} establishes the upper bounds in \eqref{eq:main} and shows that $F$ has infinitely many components almost surely. Propositions~\ref{prop:forest-lower} and~\ref{prop:invasion-lower} establish the matching lower bounds for $\tau_F$ and $g$.
\end{proof}

\begin{proof}[Proof of Theorem~\ref{thm:main}]
Fitzner and van der Hofstad \cite[Theorem~1.4]{FH} establish \MF{} for $d\ge 11$, and \cite[Theorem 1.1]{TP} extends it to dimensions $d\ge 7$. Applying Theorem~\ref{thm:criterion} completes the proof.

\end{proof}

{
\section*{Declaration on the use of AI}
\label{sec:ai}

The results of this paper were obtained through  interaction with
generative AI.  
\begin{enumerate}

\item \textbf{The question, and a first pass over the dimension.}
One of us (Y.P.) has been thinking about MSF connectivity for 20 years (see~\cite{LPS}). The curent  project was motivated by recent progress on high-dimensional percolation, which led us to refine heuristics for disconnection in high dimension, building on the ideas of Newman-Stein~\cite{NS} and Jackson-Read~\cite{JR}.   We applied these heuristics to
an AI-assisted study of the connectivity question.
After the first few rounds, AI gave disconnectedness for all $d\ge 56$.  

\item \textbf{Isolating the mean-field input, and the case $d\ge 11$.}
The $d\ge 56$ argument used comparatively crude consequences of the
percolation estimates available in high dimensions.  To make the statement
sharp we changed the target at
Theorem~\ref{thm:criterion}.  This reformulation drew substantially on the
recent work \cite{GHL}.  In order to use its techniques systematically we
went through the relevant heuristics with one of the authors of \cite{GHL},
after which we let the AI continue the argument.  The outcome is the
criterion itself, which combined with \cite{FH} gives
Theorem~\ref{thm:main}\,(i).

Further exploration from these versions stalled at $d=11$.  The reason is
structural: the only percolation input is the mean-field two point function, and for the
nearest-neighbor lattice this estimate was known only from $d\ge 11$ onward
\cite{FH}, so no improvement is possible within that scheme.  A physical
picture, supplied by us and independent of the formal argument, indicated
that spread-out lattices escape the obstruction: on $G_d(R)$ the estimate
\MF{} holds for every $d>6$ once the range $R$ is large \cite{HHS}.
The AI developed this indication into Theorem~\ref{thm:main}\,(ii), giving
disconnectedness for $d\ge 7$ on sufficiently spread-out lattices, together
with the matching volume estimates.

\item \textbf{Consolidation, the case $d=10$, and formalization.}
We used AI to reorganize and condense the exposition, and made the remaining
small edits by hand after reading the arguments jointly and checking them.
Separately, an AI-assisted line of exploration that introduced further
physical heuristics and numerical methods produced a computer-assisted proof
for $\mathbb Z^{10}$, reported in the remark following
Theorem~\ref{thm:criterion} and in \cite{github}; we keep it outside the main
argument.  Finally, we used AI to formalize the proofs in Lean, including the
$d=10$ patch; the formalization is conditioned on the input references and is
available at \cite{github}.

\item \textbf{Extension to all $d\ge7$}. The present revision applies the same criterion with the estimate
of \cite{TP} in dimensions $d\ge 7$.

\end{enumerate}

   We personally checked all mathematical arguments and take full
responsibility for them  and for the final manuscript.

}

\section*{Formal verification}
\addcontentsline{toc}{section}{Computation and formal verification}

The paper is formalized in Lean~4 with Mathlib \cite{github}, and verified in Palomar Registry \cite{palomar}, conditionally on the input results quoted from the literature, which are not
themselves formalized.

\section*{Funding}
The National Natural Science Foundation of China supported
Tianyi Bai (Grant Nos.\ 12595284, 12595280, and 12501195),
Chenlin Gu (Grant Nos.\ 12622111, 12595284, and 12595280), and
Yuval Peres (Grant No.\ W2531011).

\end{document}